\documentclass{amsart}
\usepackage[utf8]{inputenc}
\usepackage{graphicx,amssymb,latexsym}
\IfFileExists{mathabx.sty}{\usepackage{mathabx}}{}
\usepackage[mathscr]{euscript}
\usepackage{tikz-cd}
\usetikzlibrary{calc,matrix,positioning,shapes.geometric,shapes.misc,trees}
\usepackage[all,cmtip]{xy}
\IfFileExists{bbold.sty}{\usepackage{bbold}}{%
  \let\amsblackboard\mathbb
  \renewcommand{\mathbb}[1]{\ifx1##1\mathord{\mathrm{1}\mkern-5mu\mathrm{1}}\else\amsblackboard{##1}\fi}%
}

\theoremstyle{plain}
\newtheorem{theorem}{Theorem}[section]
\newtheorem{corollary}[theorem]{Corollary}
\newtheorem{proposition}[theorem]{Proposition}
\newtheorem{lemma}[theorem]{Lemma}
\theoremstyle{definition}
\newtheorem{definition}[theorem]{Definition}
\newtheorem{notation}[theorem]{Notation}
\newtheorem{example}[theorem]{Example}
\theoremstyle{remark}
\newtheorem{remark}[theorem]{Remark}

\def\holim{\mathop{\rm holim}}
\def\hocolim{\mathop{\rm hocolim}}

\DeclareMathOperator{\Ho}{{\rm Ho}}
\DeclareMathOperator{\sing}{{\rm sing}}

\newcommand{\beq}{\begin{equation}}
\newcommand{\eeq}{\end{equation}}

\newcommand{\onto}{\twoheadrightarrow}

\newcommand{\into}{\hookrightarrow}

\numberwithin{equation}{section}

\renewcommand{\(}{\begin{equation}}
\renewcommand{\)}{\end{equation}}

\def\1{{\bf 1}}

\def\<{\langle}
\def\>{\rangle}

\def\lconst{\underline{\ \cdot\ }}

\numberwithin{equation}{section}


\newcommand{\RR}{\ensuremath{\mathbb R}}
\newcommand{\NN}{\ensuremath{\mathbb N}}

\newcommand{\ZZ}{\ensuremath{\mathbb Z}}

\newcommand{\CC}{\ensuremath{\mathbb C}}

\newcommand{\sset}{\ensuremath{s\mathscr{S}\mathrm{et}}}

\newcommand{\set}{\ensuremath{\mathscr{S}\mathrm{et}}}

\newcommand{\map}{\mathrm{Map}}
\def\colim{\mathop{\rm colim}}

\def\sm{{\rm C}^{\infty}}

\def\Cart{{\sf Cart}}
\def\PSh{\mathscr{PS}{\rm h}}

  \def\smAb{{\rm C}^{\infty}\mathscr{A}{\rm b}}
    \def\Ab{\mathscr{A}{\rm b}}

\title{On the differential cohomology of smooth stacks}
\author{Daniel Grady}

\begin{document}

\begin{abstract}
We establish a differential cohomology hexagon for smooth stacks relating differential cohomology to integral cohomology and differential forms. Applying this result to homotopy orbit stacks, we obtain a Borel-type model for equivariant differential cohomology. As a consequence, we compute the full differential cohomology rings of the moduli stacks of principal $G$-bundles, both with and without connection, for every compact connected Lie group $G$.
\end{abstract}

\maketitle

\setcounter{tocdepth}{1}
\tableofcontents

\section{Introduction}
The study of differential refinements of cohomology theories began with the work of Cheeger and Simons in \cite{CS}. The motivation for the construction was to produce a theory capable of incorporating secondary invariants, such as the Chern--Simons invariant. Since its conception, the theory has found many applications to physics. Notably, it was discussions with Edward Witten on quantization of the M5 brane that led Hopkins and Singer to generalize the construction to other cohomology theories in \cite{HS}. 

Despite being of considerable interest in physics, very few computations of differential cohomology groups exist in the literature. Part of the reason for this is that for smooth manifolds, the groups are very large, containing an infinite dimensional vector space over $\RR$, and it is not even clear how to meaningfully identify these groups. 

It is an interesting question whether explicit computations are more tractable if one replaces a smooth manifold by a moduli stack, such as the classifying stack of principal $G$-bundles with connection $\mathbf{B}_{\nabla}G$. Differential forms on moduli stacks must satisfy a strong naturality requirement, which often forces the space of forms to be finite dimensional. Notably, Freed and Hopkins \cite{FH} show that the (basic form) de Rham \emph{complex} of $\mathbf{B}_{\nabla}G$ is the just the differentially graded algebra of invariant polynomials in $\mathfrak{g}^{\vee}$, equipped with the trivial differential. This result provides some indication that explicit computations of differential cohomology theories of $\mathbf{B}_{\nabla}G$ are possible in terms of invariant polynomials. 

The purpose of this article is to provide a good definition of the differential cohomology ring for a smooth stack with values in a graded ring $A$ of finite type (finitely generated in each degree). We will show that the resulting theory fits into a hexagon diagram that resembles the usual differential cohomology hexagon diagram (Theorem \ref{cohfiberdiag}). Finally, we apply the results to the moduli stacks $\mathbf{B}G$ and $\mathbf{B}_{\nabla}G$ and give a complete characterization of the differential cohomology ring of these stacks (Theorems \ref{bgring} and \ref{bnablagring}). We also show that one can use the result to recover a differential cohomology hexagon diagram for equivariant differential cohomology, which is comparable to the definitions by Gomi in \cite{Gomi} and  K\"ubel--Thom in \cite{KT}. 

 Although we have formulated the results for coefficients in an arbitrary graded ring of finite type, this generality is not essential for the applications. The reader who is interested in the case of ordinary differential cohomology is encouraged to just consider the case where $A=\ZZ$ (concentrated in degree 0) throughout. The main purpose of formulating the results in this generality is so that they can be applied in the companion to this paper \cite{Kthry}, which computes the (connective) differential $K$-theory of $\mathbf{B}_{\nabla}G$. There, we will need to consider coefficients in the graded ring $\ZZ[u]$, $|u|=2$. By convention, we take graded ring to mean graded $\ZZ$-algebra, so that $A_0=\ZZ$.

The paper is organized as follows. In Section \ref{localho}, we review Barwick's work on enriched Bousfield localization \cite{Barwick} as well as Schreiber's work on cohesive $\infty$-topoi \cite{Urs}. We apply these results to the enriched categories of presheaves with values in chain complexes and presheaves with values in simplicial sets. In Section \ref{formsonstacksec}, we define the complex of $A$-valued forms on smooth stacks, as well as the complex of basic $A$-valued forms. In Section \ref{derhamthmsec}, we prove prove a {\v C}ech--de Rham type theorem for smooth stacks. In Section \ref{diffcohsec}, we define the $A$-valued differential cohomology of a smooth stack and show that it is characterized by a hexagon diagram. In Section \ref{apps}, we use the results to compare with equivariant differential cohomology and compute the differential cohomology of $\mathbf{B}G$ and $\mathbf{B}_{\nabla}G$.

\def\smsset{{\rm C}^{\infty}{\rm s}\mathscr{S}{\rm et}}
\def\smset{{\rm C}^{\infty}\mathscr{S}{\rm et}}

\def\symgpd{{\rm s}\mathscr{G}{\rm pd}^{\otimes}}

\subsection*{Acknowledgments}

We thank Urs Schreiber, Hisham Sati, Dan Berwick-Evans, Owen Gwilliam, Arun Debray, and Dmitri Pavlov for useful conversations about differential cohomology, which inspired the present work.

\def\smset{{\rm C}^{\infty}\mathscr{S}{\rm et}}

\section{Local homotopy theory of enriched presheaves}\label{localho}

The goal of this section is to establish the general framework needed to define the differential cohomology of a smooth stack. Following the sheaf theoretic perspective, we want to make sense of a {\v C}ech--Deligne cocycle on a smooth stack. Fortunately, it has been more or less clear since the work of Fiorenza--Schreiber--Stasheff in \cite{FSS} and Schreiber in \cite{Urs} how one should go about this. The basic idea is to consider a stack as a simplicial presheaf on the site of cartesian spaces. Then a {\v C}ech--Deligne cocycle on $X$ is simply a derived map 
\begin{equation}\label{dermap}
X\to \mathbf{B}^n_{\nabla}{\rm U}(1)
\end{equation}
in a certain model structure on simplicial presheaves, where $\mathbf{B}^n_{\nabla}{\rm U}(1)$ is the the simplicial presheaf obtained from the Deligne complex by applying the Dold--Kan functor. Moreover, the Deligne cohomology in degree $(n+1)$ of $X$ can be defined by taking the connected components of the space of derived maps \eqref{dermap}. 

In the present work, we will need to make use of the entire {\v C}ech--Deligne complex on a smooth stack $X$, i.e., the chain complex of derived maps of the form \eqref{dermap}. Following the Fiorenza--Schreiber--Stasheff approach, we  use the work of Barwick on enriched Bousfield localization to show that this indeed leads to a sensible definition which is compatible with \cite{FSS}. 

We will start as general as possible and consider presheaves with values in a monoidal model category ${\sf V}$. We will then specialize ${\sf V}=\sset,\mathscr{C}{\rm h}$ afterward. Following \cite{FSS}, we will work over the site of cartesian spaces (\cite[Definition A.3]{FSS}), whose definition is recalled below. 
\begin{definition}\label{cart}
Let $\Cart$ denote the category defined as follows.
\begin{itemize}
\item Objects are open subsets $U\subset \RR^n$ for some $n\in \NN$, such that $U$ is diffeomorphic to $\RR^n$. 
\item Morphisms are smooth maps between open subsets of $\RR^n$. 
\end{itemize}
The category admits a structure of a site (\cite[Definition C.2.1.1]{Johnstone}), where covering families are given by good open covers. In more detail, a covering family $\{U_a\to U\}_{a\in A}$ is an open cover of $U$ such that every $n$-fold intersection $U_{a_1}\cap \hdots \cap U_{a_n}$ is either empty or is diffeomorphic to $\RR^{{\rm dim}(U)}$ (see \cite[Corollary A.1]{FSS} for a proof that this indeed defines a coverage). 
\end{definition}

We will consider the category of presheaves on cartesian spaces with values in a monoidal category ${\sf V}$:
\begin{equation}\label{Vpresheaves}
\sm{\sf V}:=\PSh(\Cart,{\sf V}).
\end{equation}
If the objects of ${\sf V}$ are called \emph{gadgets}, then we call the objects of $\sm{\sf V}$, \emph{smooth gadgets}. As indicated by the notation, the category $\sm{\sf V}$ has objects that behave like smoothly parametrized families of objects of ${\sf V}$. An object $X\in \sm{\sf V}$ sends a cartesian space $U\in \Cart$ to an object $X(U)\in {\sf V}$ and we think of an element in $X(U)$ (a morphism $f:1\to X(U)$ in ${\sf V}$) as a smooth map $f:U\to X$. 

If ${\sf V}$ is cocomplete, then we have the enriched Yoneda embedding
\begin{equation}\label{yoneda}
y_{\sf V}:\Cart\into \sm{\sf V}, \qquad W\mapsto \left(U\mapsto \coprod_{C^{\infty}(U,W)}1\right),
\end{equation}
where $1\in {\sf V}$ is the monoidal unit. If ${\sf V}$ is also complete, then the category of presheaves \eqref{Vpresheaves} is also ${\sf V}$-enriched via the end (see \cite{DK})
\begin{equation}\label{Venrich}
{\sf V}(X,Y)=\int_{U\in \Cart}{\sf V}(X(U),Y(U)).
\end{equation}
 
Next, we will want to be able to do homotopy theory in $\sm {\sf V}$, for various choices of ${\sf V}$. To this end, recall that a \emph{monoidal model category} ${\sf V}$ (\cite[Definition 4.2.6]{Hovey}) is a model category, together with a symmetric monoidal structure $({\sf V},\otimes ,1)$ such that:
\begin{enumerate}
\item The monoidal product $\otimes :{\sf V}\times {\sf V}\to {\sf V}$ is a left Quillen bifunctor; 
\item For all cofibrant $V\in {\sf V}$, the map
$$Q 1\otimes V\to 1\otimes V\cong V$$
induced by the cofibrant replacement $Q1\to 1$ is a weak equivalence. 
\end{enumerate}
The following are classic examples of monoidal model categories
\begin{itemize}
\item The category of simplicial sets $\sset$, together with the cartesian product $\times$ and the Kan--Quillen model structure.
\item The category of unbounded chain complexes, together with the tensor product of chain complexes and the projective model structure. 
\item The category symmetric spectra, together with the smash product of symmetric spectra and the stable model structure. 
\end{itemize}

Moving on to the category of ${\sf V}$-valued presheaves, Barwick shows that when ${\sf V}$ is tractable, the category $\sm{\sf V}$ admits a unique \emph{projective model structure} (Barwick \cite[Theorem~2.14, Proposition~2.18]{Barwick}) such that a natural transformation $t:X\to Y$
is a fibration (respectively weak equivalence)
if for every $c\in {\sf C}$ the map $t_c:X(c)\to Y(c)$ is a fibration (respectively weak equivalence) in~${\sf V}$. Moreover, if ${\sf V}$ is a monoidal model category, then $\PSh({\sf C},{\sf V})$ is a ${\sf V}$-enriched model category.
If ${\sf V}$ is left proper, then so is $\PSh({\sf C},{\sf V})$.

In general it is not enough to just work with the projective model structure on presheaves. To include the homotopical sheaf gluing condition (i.e., homotopy descent), we will need to pass to a left Bousfield localization of the projective model structure. We first recall the definition of a left Bousfield localization.

\begin{definition}
\label{left.Bousfield.localization}
(Barwick \cite[Definition~4.2]{Barwick})
Suppose $M$ is a model category and $S$ is a set of morphisms in~$M$.
The {\it left Bousfield localization\/} of~$M$ at~$S$ is a model category $L_S M$ equipped with a left Quillen functor $F:M\to L_S M$
that satisfies the following universal property.
\begin{itemize}
\item For any model category~$N$, composition with~$F$ induces a bijection between left Quillen functors $L_S M\to N$
and left Quillen functors $G:M\to N$ such that the left derived functor of~$G$ sends elements of $S$ to weak equivalences in~$N$.
\end{itemize}
An object $X\in M$ is {\it $S$-local\/} if for every morphism $f:Y\to Z$ in~$S$, the induced map $\mathbb{R}\map(Z,X)\to \mathbb{R}\map(Y,X)$ is a weak equivalence.
A morphism $f:Y\to Z$ is an {\it $S$-local equivalence\/} if, for every $S$-local object~$X$, the induced map $\mathbb{R}\map(Z,X)\to \mathbb{R}\map(Y,X)$ is a weak equivalence.
Here $\mathbb{R}\map(-,-)$ denotes the simplicial enrichment via hammock localization \cite[Definition~3.60]{Barwick}.
\end{definition}

A theorem of Smith establishes the existence of left Bousfield localizations for a wide variety of model categories. If  $M$ is a left proper combinatorial model category and $S$ is a set of morphisms in~$M$.
Then the left Bousfield localization (Definition \ref{left.Bousfield.localization}) of~$M$ at~$S$ exists and is a left proper combinatorial model category.

Although this result is very useful for establishing the existence of left Bousfield localizations, the resulting homotopy theory is not necessarily compatible with the enrichment, in the case when the model category is ${\sf V}$-enriched. Fortunately, Barwick also establishes the existence of \emph{enriched} left Bousfield localizations in a wide variety of cases. We first recall the definition of an \emph{enriched} left Bousfield localization. 

\begin{definition}
\label{left.Bousfield.localization.enriched}
(Barwick \cite[Definition~4.42, Definition~4.45]{Barwick})
Let ${\sf V}$ be a monoidal model category. Suppose $M$ is a ${\sf V}$-enriched model category and $S$ is a set of morphisms in~$M$.
The {\it enriched left Bousfield localization\/} of~$M$ at~$S$ is a model category $L_S M$ equipped with a ${\sf V}$-enriched left Quillen functor $F:M\to L_S M$
that satisfies the following universal property.
\begin{itemize}
\item For any ${\sf V}$-enriched model category~$N$, composition with~$F$ induces a bijection between ${\sf V}$-enriched left Quillen functors $L_S M\to N$
and ${\sf V}$-enriched left Quillen functors $G:M\to N$ such that the left derived functor of~$G$ sends elements of $S$ to weak equivalences in~$N$.
\end{itemize}
An object $X\in M$ is called \emph{$({\sf V}/S)$-local} if for every morphism $f:Y\to Z$ in~$S$, the induced map $\mathbb{R}M_{\sf V}(Z,X)\to \mathbb{R}M_{\sf V}(Y,X)$ is a weak equivalence.
A morphism $f:Y\to Z$ is an {\it $({\sf V}/S)$-local equivalence\/} if, for every $S$-local object~$X$, the induced map $\mathbb{R}M_{\sf V}(Z,X)\to \mathbb{R}M_{\sf V}(Y,X)$ is a weak equivalence.
Here $\mathbb{R}M_{\sf V}(-,-)$ denotes the derived enriched mapping object.
\end{definition}

Barwick shows that if ${\sf V}$ is tractable and $M$ is a left proper tractable ${\sf V}$-enriched model category and $S$ is a set of morphisms in $M$, then the \emph{enriched} left Bousfield localization also exists and satisfies the same conditions as the ordinary left Bousfield localization, replacing $S$-local with $({\sf V}/S)$-local (\cite[Theorem 4.46]{Barwick}).

Since we have defined two different left Bousfield localizations, namely the ordinary one (Definition \ref{left.Bousfield.localization}) and the enriched one (Definition \ref{left.Bousfield.localization.enriched}), we would like to be able to compare two resulting model structures. These do not always agree (for example in the case of presheaves of unbounded chain complexes), however they do agree when the enriching category is homotopy generated by the monoidal unit. More precisely, we have the following. 

\begin{proposition}
\label{localization.automatically.enriched}
Suppose ${\sf V}$ is a monoidal model category. Suppose that the monoidal unit $\{{\bf 1}_{\sf V}\}$ is a set of homotopy generators of~${\sf V}$.
That is, every object of~${\sf V}$ is weakly equivalent to the homotopy colimit of a small diagram with all objects given by ${\bf 1}_{\sf V}$.
Suppose $M$ is a ${\sf V}$-enriched left proper combinatorial model category and $S$ is a set of morphisms in~$M$.
The left Bousfield localization $L_SM$ is agrees with the ${\sf V}$-enriched Bousfield localization.

\end{proposition}

\begin{proof}
Observe that the proof of \cite[Proposition~4.47]{Barwick} works more generally for \emph{enriched} model categories, by replacing the internal homs in monoidal categories with enriched homs in enriched categories. Thus, by \cite[(4.47.B) of Proposition~4.47]{Barwick} it suffices to show that for every $f\in S$ the map ${\bf 1}_{\sf V}\otimes^{\mathbb{L}} f=Q{\bf 1}_{\sf V}\otimes f$ is a weak equivalence. But this follows immediately from the unit axiom for ${\sf V}$.
\end{proof}

\begin{notation}\label{notations}
Let ${\sf V}$ be a monoidal model category. Throughout the paper, we will denote presheaves on $\Cart$ with values in ${\sf V}$ by 
$$\sm{\sf V}:=\PSh(\Cart,{\sf V}).$$
Since we will almost always consider the enrichment of $\sm{\sf V}$ in ${\sf V}$, we let $\sm{\sf V}(x,y)$ denote the ${\sf V}$-enriched hom between two objects $x,y\in \sm{\sf V}$. In the case where ${\sf V}$ is simplicial, we denote the derived simplicial mapping space between two objects $x,y\in \sm{\sf V}$ by $\map(x,y)$. 
\end{notation}

%

We summarize the work of Barwick in \cite{Barwick} in the following theorem, which will be used throughout the present work.

\begin{theorem}(Barwick \cite[Proposition~4.47, Corollary~4.53, Theorem 4.58]{Barwick}) \label{enriched.left.Bousfield.localization} \label{simplicialpreshvs} \label{preshvschain}
Let ${\sf V}$ be a left proper, tractable monoidal model category such that the unit $1_{\sf V}$ is cofibrant. Consider the category of ${\sf V}$-enriched presheaves $\sm{\sf V}$ (Notation \ref{notations}). For a covering family $\{U_{a}\to U\}_{a\in A}$ of an object $U\in \Cart$, we let $R_{\{U_{a}\to U\}}\to yU$ denote the sieve generated by the cover. We also write $U_{\alpha}=U_{\alpha_1}\cap \cdots \cap U_{\alpha_n}$, omitting empty intersections. 
Then the enriched left Bousfield localization of projective model structure at the set of morphisms 
\begin{equation}
R_{\{U_a\to U\}}\cdot 1_{\sf V}\to y_{\sf V}U,\quad U\in {\sf C} \label{cechmaps}
\end{equation}
exists. Moreover, the resulting model category satisfies the following:
\begin{enumerate}
\item the fibrant objects are objectwise fibrant objects in ${\sf V}$ that are $({\sf V}/S)$-local objects (Definition \ref{left.Bousfield.localization.enriched}). Moreover, an object $X$ is local if and only if for every multi-index $\alpha:[n]\to A$, the canonical maps 
$
U_{\alpha}\to U
$
induce a weak equivalence 
\begin{align*}
\RR\sm{\sf V}(y_{\sf V}U,X) \simeq \holim_{[n]\in \Delta} \prod_{\alpha:[n]\to A}\RR\sm{\sf V}(y_{\sf V}U_{\alpha},X) ,
\end{align*}
where $\RR\sm{\sf V}(-,-)$ denotes the derived ${\sf V}$-enriched hom in the \emph{projective} model structure (Notation \ref{notations});
\item weak equivalences are $({\sf V}/S)$-local weak equivalences (Definition \ref{left.Bousfield.localization.enriched});
\item cofibrations and acyclic fibrations are cofibrations and acyclic fibrations (resp.) in the projective model structure;
\item the model structure is ${\sf V}$-enriched;
\item the model category is tractable;
\item the model category is a monoidal model category.
\end{enumerate}
If ${\sf V}$ also satisfies the conditions of Proposition \ref{localization.automatically.enriched}, then in addition to (1)--(6) above, the resulting model category also satisfies the following:
\begin{enumerate}
\item[(7)] the fibrant objects are objectwise fibrant objects in ${\sf V}$ that are $S$-local objects (Definition \ref{left.Bousfield.localization}). Moreover, if ${\sf V}$ is simplicial, then an object $X$ is local if and only if for every multi-index $\alpha:[n]\to A$, the canonical maps 
$
U_{\alpha}\to U
$
induce a weak equivalence 
\begin{align*}
\RR\map(y_{\sf V}U,X) \simeq \holim_{[n]\in \Delta} \prod_{\alpha:[n]\to A}\RR\map(y_{\sf V}U_{\alpha},X) ,
\end{align*}
where $\RR\map(-,-)$ denotes the derived simplicial mapping space;
\item[(8)] weak equivalences are $S$-local weak equivalences (Definition \ref{left.Bousfield.localization}).
\end{enumerate}
\end{theorem}
\begin{proof}
The only statement that needs proof is the characterization of local objects in (1) and (7). We prove (1); the proof of (7) is analogous. First, we consider the special case where ${\sf V}=\sset$. Let $R_{\{U_a\to U\}}$ be the covering sieve generated by $\{U_a\to U\}$. Let $C(\{U_a\})$ denote the {\v C}ech nerve of the cover (Definition \ref{cechnerve}). By \cite[Proposition A.1]{DHI}, the map $C(\{U_{\alpha}\})\to \pi_0C(\{U_{\alpha}\})=R_{\{U_a\to U\}}$ is an objectwise weak equivalence. Since the simplicial presheaf $C(\{U_{\alpha}\})$ is the homotopy colimit over the diagram of its simplices, it follows that the map
\begin{equation}\label{nervemaps}
\hocolim_{[n]\in \Delta^{\rm op}} C(\{U_{\alpha}\})_n\simeq C(\{U_a\}) \to \colim_{[n]\in \Delta^{\rm op}}C(\{U_{\alpha}\})=R_{\{U_a\to U\}}
\end{equation}
is a weak equivalence and formula (1) holds by taking derived maps into $X$. For the general case, choose a cosimplicial framing $\mathbb{1}$ such that $\mathbb{1}_0=1_{\sf V}$ and consider the corresponding tensoring  
$$
-\otimes \mathbb{1}: \sset\to {\sf V}, \quad \left(K\mapsto \int^{[n]\in \Delta}K_n\cdot \mathbb{1}_n\right)
$$
By \cite[Corollary 5.4.4]{Hovey}, this defines a left Quillen functor. Evaluating \eqref{nervemaps} at an arbitrary object $T\in \Cart$ yields a weak equivalence between cofibrant objects. Since all objects in $\sset$ are cofibrant, the functor $\otimes \mathbb{1}$ is already derived and the homotopy colimit can be commuted out, yielding a weak equivalence 
    $$
    \hocolim_{[n]\in \Delta^{\rm op}} \left(C(\{U_{\alpha}\})_n\otimes^{\mathbb{L}} \mathbb{1}\right)\to R_{\{U_{a}\to U\}}\otimes \mathbb{1}\cong R_{\{U_a\to U\}}\otimes 1_{\sf V},
    $$
where the last isomorphism follows from the fact that $ R_{\{U_a\to U\}}$ is a presheaf of sets. Formula (1) then follows by taking derived maps into $X$. 
\end{proof}


\subsection{Smooth simplicial sets} We consider the category 
$$\sm\sset:=\PSh(\Cart,\sset),$$
equipped with the local projective model structure of Theorem \ref{enriched.left.Bousfield.localization}, with ${\sf V}=\sset$. 

\begin{definition}\label{cechnerve}
Let $U\in \Cart$ be a cartesian space and let $\{U_a\to U\}_{a\in A}$ be a good open cover (Definition \ref{cart}). We define the \emph{Cech nerve} of $\{U_a\to U\}$, denoted $C(\{U_a\})$, as the simplicial object in $\smsset$ whose $n$-th level is given by coproduct of $n$-fold fiber products
\begin{equation}\label{goodsitereps}
C(\{U_{\alpha}\})_n=\coprod_{\alpha:[n]\to A} y_{U_{\alpha_0\alpha_1\cdots\alpha_n}}\in \sm\sset.
\end{equation}
where $y$ is the Yoneda embedding, and $U_{\alpha_0\alpha_1\cdots\alpha_n}$ denotes the $n$-fold intersection. The face and degeneracy maps are the obvious ones, induced by the projections out of the fiber product. 
\end{definition}

From the proof of Theorem \ref{enriched.left.Bousfield.localization} (in particular, the weak equivalence \eqref{nervemaps}), the localization at covering sieves coincides with the localization at the {\v C}ech nerve maps $C(\{U_a\})\to U$ (Definition \ref{cechnerve}).


There are several adjoint Quillen functors relating $\smsset$ and $\sset$. The most primitive of these functors is the constant presheaf functor. This functor admits both a left and right adjoint by Kan extension (in this case, they are just the colimit and limit functors, respectively). We denote the left and right Kan extensions (the colimit functor and limit functors) by (respectively) 
$$|\cdot |:\smsset\to \sset, \quad \Gamma:\smsset\to \sset.$$

The functor $|\cdot|$ will be especially useful in the present work. This is the so-called \emph{shape functor}, which sends a smooth simplicial set to its geometric homotopy type. For example, the moduli stack $\mathbf{B}_{\nabla}G$ of principal $G$-bundles with connection can be encoded as an object in $\smsset$ and its geometric homotopy type is the classifying space of the underlying topological group $BG$. As was shown in \cite{Urs}, the functors $|\cdot|$ and $\Gamma$ have good homotopical properties, which we summarize below.

\begin{proposition}(\cite[Proposition 3.4.18, Proposition 4.4.6]{Urs}) \label{cohesive}
We have a quadruple Quillen adjunction at the level of the local projective model structure $\vert \cdot \vert\dashv \lconst \dashv\Gamma\dashv \sharp$:
$$
\xymatrix{
\smsset_{\rm proj,loc}\ar@{{x}->}@<.4cm>[rr]^-{\vert\cdot \vert}\ar@<-.15cm>[rr]|-{\Gamma} && \sset\ar@{_{(}->}@<-.15cm>[ll]|-{\lconst} \ar@{_{(}->}@<.4cm>[ll]^-{\sharp}
}
$$
where the functors are defined by the following formulas:
\begin{itemize}
\item $\Gamma(X)=X(1)$
\item $\vert X\vert=\colim_{U\in {\Cart^{\rm op}}}X(U)$
\item $\underline{Y}(U)=Y$
\item $\sharp Y(U)=Y^{\Gamma(y_U)}$,
\end{itemize}
the derived functor $\mathbb{L}|\cdot |$ preserves finite homotopy products and $\RR\lconst$ and $\RR\sharp$ are homotopically fully faithful. 
\end{proposition}

\subsection{Smooth chain complexes} We consider the category 
$$\sm\mathscr{C}{\rm h}:=\PSh(\Cart,\mathscr{C}{\rm h}),$$ 
equipped with the local projective model structure of Theorem \ref{enriched.left.Bousfield.localization}, with ${\sf V}=\mathscr{C}{\rm h}$. The usual constructions of homological algebra hold for $\sm\mathscr{C}{\rm h}$, by performing constructions objectwise. In particular, we have the following.

\begin{definition}\label{homalgdefs}
 Let $X,Y\in \sm\mathscr{C}{\rm h}$. We define the following objects.
\begin{enumerate}
\item For $n\in \ZZ$, \emph{the $n$-fold shift functor}
$$X[n]_k=X_{k-n}, \quad d_{X[n]_k}=(-1)^nd_{X_{k-n}}.$$
\item For $n\in \ZZ$, \emph{the stupid truncation functors}
$$(\tau_{\leq n}X)_k=\left\{\begin{array}{cc}
X_k & k\leq n
\\
0 & \text{otherwise} \end{array}\right. \quad d_{(\tau_{\leq n}X)_k}=\left\{\begin{array}{cc} d_{X_k} & k\leq n
\\
0 & \text{otherwise}\end{array}\right.$$

$$(\tau_{\geq n}X)_k=\left\{\begin{array}{cc}
X_k & k\geq n
\\
0 & \text{otherwise} \end{array}\right. \quad d_{(\tau_{\geq n}X)_k}=\left\{\begin{array}{cc} d_{X_k} & k\geq n
\\
0 & \text{otherwise}\end{array}\right. .$$
\item For $n\in \ZZ$, \emph{the smart truncation functors}
$$(b_{\leq n}X)_k=\left\{\begin{array}{cc}
X_k & k< n
\\
X_k/BX_k & k=n
\\
0 & \text{otherwise} \end{array}\right. \quad d_{(b_{\leq n}X)_k}=\left\{\begin{array}{cc} d_{X_k} & k\leq n
\\
0 & \text{otherwise}\end{array}\right.$$

$$(z_{\geq n}X)_k=\left\{\begin{array}{cc}
X_k & k> n
\\
ZX_n & k=n
\\
0 & \text{otherwise} \end{array}\right. \quad d_{(\tau_{\geq n}X)_k}=\left\{\begin{array}{cc} d_{X_k} & k\geq n
\\
0 & \text{otherwise}\end{array}\right. ,$$
where $ZX_k\subset X_k$ is the subobject of cycles and $BX_k\subset X_k$ is the subobject of boundaries. 
\item For $n\in \ZZ$, the complexes
$$T_nX=\tau_{\leq n}\tau_{\geq n}X, \quad Z_nX=\tau_{\geq n}z_{\leq n} X, \quad H_nX=b_{\geq n}z_{\leq n} X,$$
given by the presheaf $X_n$, the cycles $Z(X_n)$ and the homology $H_n(X)$, concentrated in degree $n$ (respectively).
\item For a morphism $f:X\to Y$, \emph{the mapping cone of $f$}
$$C(f)=X[1]\oplus Y, \quad d_{C(f)}=\left(\begin{array}{cc} d_{X[1]} & 0
\\
f[1] & d_{Y}\end{array}\right)$$
\item For $n\in \ZZ$, the \emph{Ext functors}
$${\rm Ext}_{\mathscr{A}{\rm b}}^n(X,Y)=H_{-n}\RR\sm\mathscr{C}{\rm h}(X,Y)\in \mathscr{A}{\rm b}$$
where $\RR\sm\mathscr{C}{\rm h}$ denotes the derived mapping chain complex (Notation \ref{notations}). 
\end{enumerate}
\end{definition}

To relate sheaves of chain complexes and simplicial presheaves, we will use the Dold--Kan correspondence. Let $\mathscr{C}{\rm h}_{\geq 0}$ denote the category of non negatively graded chain complexes. Recall the Dold--Kan functor $K:\mathscr{C}{\rm h}_{\geq 0}\to \sset$ denote the functor $K$ that sends a chain complex $C$ to the simplicial set
$$K(C)_n=\bigoplus_{[n]\onto [k]}C_k, \quad d_i(c_f)_{e(fd^i)}=m(fd^i)^*c_f, \quad s_i(c_f)_{fs^i}=c_f,$$
where given $f:[n]\to [m]$, $f=m(f)e(f)$ is the epi-mono factorization \cite[Section III]{GoerssJardine}. Recall also the normalized Moore functor $N:\sset\to \mathscr{C}{\rm h}_{\geq 0}\subset \mathscr{C}{\rm h}$ defined on a simplicial set $X$ by 
\begin{equation}\label{moorefunct}
N(X)_n=\bigcap_{i=0}^{n-1}\ker(d_i)\subset \ZZ(X)_n, \quad d=(-1)^nd_n,
\end{equation}
where $\ZZ$ denotes the free simplicial abelian group functor. The pair of functors defines an $\sset$-enriched Quillen adjunction $N\dashv K$ (\cite[Section II.4 item 5 ]{Quillen}, see \cite[Section III.2]{GoerssJardine} for a textbook account), where $\mathscr{C}{\rm h}_{\geq 0}$ is equipped with the projective model structure and $\sset$ is equipped with the standard model structure.

By applying the functors $N$ and $K$ objectwise we get an induced adjunction at the level of presheaves 
\begin{equation}\label{induceddk}
\xymatrix{
\smsset\ar@<.1cm>[r]^{N} & \sm\mathscr{C}{\rm h}_{\geq 0}\ar@<.1cm>[l]^{K}.
}
\end{equation}
and we would like this adjunction to descend to a Quillen adjunction at the level of the local projective model structure. This turns out to indeed be the case. 
\begin{proposition}\label{DoldKan}
The pair of functors $N:\sset\to \mathscr{C}{\rm h}_{\geq 0}$ and $K:\mathscr{C}{\rm h}_{\geq 0}\to \sset$ induce a Quillen adjunction $N\dashv K$: 
$$
\xymatrix{
\sm\sset_{{\rm proj},{\rm loc}}\ar@<.1cm>[r]^{N} & \sm\mathscr{C}{\rm h}_{\geq 0,{\rm proj},{\rm loc}}\ar@<.1cm>[l]^{K}
}
$$
where both sides are equipped with the local projective model structure of Theorem \ref{preshvschain}, taking ${\sf V}=\sset$ and $\mathscr{C}{\rm h}_{\geq 0}$, respectively.
\end{proposition}
\begin{proof}
We first observe that the adjunction \eqref{induceddk} is a Quillen adjunction at the level of just the projective model structure. Indeed, the functor $K$ is clearly right Quillen, since fibrations and acyclic fibrations are given objectwise and $K$ is defined by applying the usual Dold-Kan functor objectwise.

Since ${\sf V}=\mathscr{C}{\rm h}_{\geq 0}$ is homotopy generated by the monoidal unit $\ZZ[0]$, Property (7) of Theorem \ref{enriched.left.Bousfield.localization} applies. We first claim that $K$ sends local objects to local objects. Since the monoidal unit of $\mathscr{C}{\rm h}_{\geq 0}$ is $\ZZ[0]$, we have $y_{\mathscr{C}{\rm h}}U=NU$ for all $U\in \Cart$ (See \eqref{yoneda} for notation). Since $N$ is a left Quillen functor at the level of the projective model structure, the corresponding left derived functor is homotopy cocontinuous in the projective model structure. We have a string of weak equivalences
\begin{align*}
\RR\map(NC(\{U_a\}), X) &\simeq \RR\map\left(\mathbb{L}N\left(\hocolim_{[n]\in \Delta} \coprod_{\alpha:[n]\to A}U_{\alpha}\right), X\right)
\\
&\simeq \holim_{[n]\in \Delta}\prod_{\alpha:[n]\to A}\RR\map(\mathbb{L}N U_{\alpha}, X)
\\
&\simeq \holim_{[n]\in \Delta}\prod_{\alpha:[n]\to A}\RR\map(y_{\mathscr{C}{\rm h}} U_{\alpha}, X)
\end{align*}
By 2-out-of-3, it follows immediately that the the map in (7) of Theorem \ref{enriched.left.Bousfield.localization} is a weak equivalence if and only if the map $\RR\map(NU,X)\to \RR\map(NC(\{U_a\}), X)$ is a weak equivalence. By adjunction, it follows that if $X$ is local and projective fibrant, then $KX$ is local. Again by adjunction, it now follows that $N$ preserves local weak equivalences between cofibrant objects. Since cofibrations in the projective model structure and the local model structure coincide, it follows that $N$ also preserves cofibrations. Finally, by property (5) of Theorem \ref{enriched.left.Bousfield.localization}, the model category $\sm\sset$ has a small set of generating trivial cofibrations with cofibrant domains, so $N$ preserves generating trivial cofibrations. By exploiting the lifting property against fibrations, it now follows that $N$ preserves all trivial cofibrations in the local projective model structure. 
\end{proof}

It will often be convenient for us to work with the usual alternating face map complex instead of its normalized counterpart. The following proposition shows that there is no danger working with this alternative, up to local quasi-isomorphism. 
\begin{proposition}\label{normchain}Let  
$$C:\smsset_{\rm proj,loc}\to (\sm\mathscr{C}{\rm h}_{\geq 0})_{\rm proj,loc}$$ 
be the functor that takes the alternating face map complex objectwise. That is,
$$(CX)(U)=C(X(U)), \quad U\in \Cart.$$
Then $C$ sends cofibrant objects to cofibrant objects and the inclusion $NX\into CX$ of the normalized Moore complex is a weak equivalence in the local projective model structure. 
\end{proposition}
\begin{proof}
For the first statement, we recall that cofibrant objects in the Bousfield localization coincide with cofibrant objects in the projective model structure. In the projective model structure, an acyclic fibration $f:Y\to Z$ is an objectwise quasi-isomorphism that is degreewise surjective. If $X$ is cofibrant, then it is a degreewise coproduct of representables (see \cite{Dugger}). Hence, $CX$ is bounded below and is levelwise a direct sum of representables. As in the proof of \cite[Lemma 2.3.6]{Hovey}, given $g:CX\to Z$, we lift $g$ to a map $h:CX\to Y$ such that $fh=g$ by induction on the levels of $CX$, using degreewise surjectivity and the enriched Yoneda lemma at each stage to produce the lift.

The second statement is immediate, since the inclusion of the Moore complex into the alternating face map complex is a natural quasi-isomorphism \cite[Theorem III 2.4]{GoerssJardine}. Hence, the inclusion $NX\into CX$ is an objectwise weak equivalence, in particular a weak equivalence in the local model structure. 
%
%
%

\end{proof}

The following Lemma allows us to compute the homotopy pullback by the usual shifted mapping cone construction in good cases. 
\begin{lemma}\label{hopullchains}
Let $X,Y,Z\in \sm\mathscr{C}{\rm h}$ be fibrant objects in the model structure of Theorem \ref{enriched.left.Bousfield.localization}, with ${\sf V}=\mathscr{C}{\rm h}$. Let $f:X\to Y$ and $g:Z\to Y$ be morphisms. Then the mapping cone
$C(f-g:X\oplus Z\to Y)[-1]$ (Definition \ref{homalgdefs}) computes the homotopy pullback $X\times_{Y}^hZ$ in $\sm\mathscr{C}{\rm h}$. 
\end{lemma}
\begin{proof}
Let $\Delta^1$ denote the simplicial 1-simplex. Then $I=N(\Delta^1)$ gives an interval object in $\mathscr{C}{\rm h}$ (\cite[Example 4.2]{BM}). Since the model structure of Theorem \ref{enriched.left.Bousfield.localization} is enriched, the pullback-power axiom is satisfied. Therefore powering $Y$ by the factorization $1\sqcup 1\into I\to 1$ yields a path object $Y\to Y^I\onto Y\times Y$ (in the sense of \cite[Definition 1.2.4]{Hovey}) and $Y^I\times_{Y}Z\onto Y$ is a fibrant replacement for $g:Z\to Y$ (since $Z$ is fibrant). Thus, the diagram $Y^I\times_{Y}Z\onto Y\leftarrow X$ is objectwise weakly equivalent to $Z\to Y\leftarrow X$. Considering the Reedy model structure on the category $a\to b\leftarrow c$, with ${\rm deg}(a)=2,{\rm deg}(b)=1, {\rm deg}(c)=0$,  the matching maps for the diagram $Y^I\times_{Y}Z\onto Y\leftarrow X$ are the three maps $Y^I\times_{Y}Z\onto Y, X\onto \ast, Y\onto \ast$, which are fibrations by assumption. Thus the diagram is Reedy fibrant. With the above Reedy structure, it is easy to see that the diagram $a\to b\leftarrow c$ has cofibrant constants. Hence, by \cite[Theorem 15.10.9]{Hirschhorn}, the limit over the diagram computes the homotopy limit. 

A direct computation computes the limit of this diagram as the kernel of the map 
\begin{equation}\label{hofib}
\epsilon-(f\oplus g):Y^{I}\oplus X\oplus Z\to Y\oplus Y,
\end{equation}
where $\epsilon:Y^{I}\to Y\times Y$ is the map induced by the inclusion $\ZZ\oplus \ZZ\to I$, is isomorphic to the $[-1]$ shifted mapping cone of the map 
$$f-g:X\oplus Z\to Y.$$
This completes the proof.
\end{proof}

\section{Differential forms on smooth stacks}\label{formsonstacksec}

In this section, we define the complex of differential forms on a smooth stack $X\in \sm\sset$, with coefficients in a graded algebra of finite type over $\CC$.  

\begin{definition}\label{formsdef}
For each $q\in \NN$, we define the smooth abelian group of $q$-forms $\Omega^q$ on $\Cart$ as the presheaf 
$$U\mapsto \Omega^q(U)\qquad (f:U\to V)\mapsto f^*:\Omega^q(V)\to \Omega^q(U),$$
where $\Omega^q(U)$ denotes the group of complex-valued $q$-forms on $U$. 
Letting $q$-vary, we obtain a sheaf of unbounded non positively graded chain complexes
$$\Omega^*:=\left(\hdots \to 0\to \Omega^0\overset{d}{\to}\Omega^1\overset{d}{\to}\hdots \overset{d}{\to} \Omega^q\overset{d}{\to}\right),$$
where $d$ denotes the de Rham differential. Under the wedge product of forms, this is a sheaf of differentially-graded commutative algebras. In particular, $\Omega^*$ is graded by $\ZZ_{\leq 0}$ by convention.
\end{definition}

More generally, we make the following definition. 
\begin{definition}\label{derhamcplxring}
Let $A$ be a graded algebra of finite type over $\CC$ (i.e., finitely generated in each degree). We regard $A$ as a non negatively graded chain complex equipped with the trivial differential. The \emph{complex of forms with coefficients in $A$} is defined as the presheaf of complexes
$$
\Omega^*(-,A):=\Omega^*\otimes_{\CC}A, \quad d(\omega\otimes a)=d\omega\otimes a.
$$
The presheaf $\Omega^*(-,A)$ admits the structure of a presheaf of differentially graded algebras, with multiplication $\omega\otimes a \cdot \omega'\otimes a'=(-1)^{|\omega'||a|}\omega\wedge \omega'\otimes aa'$. 
\end{definition}

Since we include the case where $A$ is infinite dimensional, we might also want to consider the \emph{procomplete} tensor product $\Omega^*\widehat{\otimes }A$, defined as the limit of truncated complexes 
$$
 \Omega^*\widehat{\otimes} A=\lim_{i,j}\Omega^*_{\geq -i}\otimes A_{\leq j}.
$$ However, it turns out that the completed tensor product is naturally isomorphic to the usual tensor product in the case of differential forms. 
\begin{lemma}\label{procomplete}
Let $A$ be a graded algebra of finite type over $\CC$.
The canonical map $\Omega^*\otimes A\to \Omega^*\widehat{\otimes}A$
is an isomorphism of presheaves of differentially graded algebras.
\end{lemma}
\begin{proof}
Fix $U\in \Cart$ and set $d={\rm dim}(U)$. Since the complex of forms $\Omega^*(U)$ vanishes in degrees below $-d$, the complex $\Omega^*(U)$ is bounded. The degree $n$ component of the canonical map is the map
$$\bigoplus_{j-i=n}\Omega^i(U)\otimes A_j\to \prod_{j-i=n}\Omega^i(U)\otimes A_j,$$
which on the $j,i$-summand sends $\omega\otimes a$ to the element whose $j,i$-component is $\omega\otimes a$ and all other components vanish. 
This is an isomorphism since there are only finitely many indices $i,j$ such that $j-i=n$ indexes a non vanishing factor on the right. 
\end{proof}

Next, we will discuss differential forms on smooth stacks. To set the stage for the definition, we recall the work of Bott, Schulman, and Stasheff in \cite{BSS} on de Rham theory of simplicial manifolds, as well as Getzler's work on equivariant de Rham theory \cite[Section 3]{Getzler}. In \cite{BSS}, it was observed that if $X_{\bullet}$ is a simplicial manifold, then one has a good notion of differential forms on $X_{\bullet}$ as the totalization of the double complex $\Omega^*(X_{\bullet})$, where the vertical differential is given by the alternating sum
$$
d_v=\sum_{i=0}^n(-1)^id_i^*, 
$$
where $d_i^*:\Omega^*(X_{n-1})\to \Omega^*(X_{n})$ is given by pulling back forms by the $i$-th face maps. The horizontal differential is just the de Rham differential $d_h=d_{\rm dR}:\Omega^{n-1}(X_{\bullet})\to \Omega^{n}(X_{\bullet})$. It turns out that, given a simplicial manifold $X_{\bullet}$, a natural extension of the de Rham theorem holds: namely, we have an isomorphism  
$$H^*(||X_{\bullet}||;\RR)\cong H^*(\Omega^*(X_{\bullet})),$$
where $||X_{\bullet}||$ is denotes the fat geometric realization of $X_{\bullet}$ \cite[Section 1]{BSS}. 

For an arbitrary smooth stack $X$, hence an object in $\sm\sset$, the definition of differential forms as the totalization of the corresponding double complex can be extended in a natural way. First, if $X\in \sm\set$, then we can define differential forms of degree $q$ on $X$ to be the set of natural transformations 
\begin{equation}\label{formsonsmoothsets}
\Omega^q(X):=\smset(X,\Omega^q),
\end{equation}
where $\Omega^q$ is the the presheaf in Definition \ref{formsdef}. The set $\Omega^q(X)$ admits an abelian group structure, inherited from the sheaf of abelian groups $\Omega^q$. In the case where $X=y(U)$ is representable, this returns the usual notion of differential forms on $U\in \Cart$, by the Yoneda lemma. More generally, if $X$ is a smooth manifold, regarded as a presheaf via its diffeological space of plots, then $\Omega^q(X)$ can again be identified with the usual group of differential $q$-forms on $X$. 

Next, a \emph{smooth stack} $X\in \sm\sset=\PSh(\Cart,\sset)$ can be regarded as a simplicial object in smooth sets, using the canonical isomorphism $\PSh(\Cart,\PSh(\Delta))\cong \PSh(\Delta,\PSh(\Cart))$, and we can again consider the totalization of the corresponding double complex. More abstractly, recall that the category of chain complexes admits a closed monoidal structure, with internal hom given by the complex
\begin{equation}\label{enrichedch}
\mathscr{C}{\rm h}(X,Y)_n:=\prod_{p\in \ZZ}\mathscr{A}{\rm b}(X_p,Y_{p+n}), \quad df=d_Yf-(-1)^nfd_X.
\end{equation}
The enrichment in chain complexes goes over to the category of smooth chain complexes $\sm\mathscr{C}{\rm h}$ (see (4) of Theorem \ref{enriched.left.Bousfield.localization}). Explicitly, the enriched hom is given by the same formula \eqref{enrichedch}, but replacing $\Ab$ with $\smAb(X_p,Y_{p+n})$ denoting the abelian group of natural transformations of smooth abelian groups. 

Given a smooth stack $X\in \sm\sset$, we let $CX\in \sm\mathscr{C}{\rm h}$ denote the alternating face map complex of the corresponding free simplicial smooth abelian group. We make the following definition, which generalizes that of \cite{BSS} (cf. \cite[Definition 1.12]{Toen} in the setting of derived stacks).
\begin{definition}\label{formsonstacks}
Let $X\in \sm\sset$ be a smooth stack and let $A$ be a graded algebra of finite type over $\CC$. We define the complex of differential forms on $X$ as the complex obtained via the enriched hom:
  $$
  \Omega^*(X,A):=\sm\mathscr{C}{\rm h}(CX,\Omega^*(-,A)).
  $$
\end{definition}

Observe that if we take $A=\ZZ$ in Definition \ref{formsonstacks} and replace $X$ by the singular simplicial set of a space $X$, then the Definition \ref{formsonstacks} is precisely the singular cohomology of $X$ with coefficients in $\ZZ$. On the other hand, if $\Omega^*(-,A)$ is replaced by the locally constant presheaf $\underline{\ZZ}$ and $X$ is replaced by the {\v C}ech nerve of an open cover of a space $X$, then Definition \ref{formsonstacks} is precisely the {\v C}ech cohomology with coefficients in $\ZZ$. We will see that Definition \ref{formsonstacks} allows us to easily compare with both singular (Theorem \ref{pavsthm}) and {\v C}ech cohomology (Proposition \ref{cechderhamthm}). 

In practice, is is useful to have an explicit formula for Definition \ref{formsonstacks}. Unwinding the definitions and using Lemma \ref{procomplete}, we have the following calculation.
\begin{lemma}\label{explicitformula}
The complex of Definition \ref{formsonstacks} is given in degree $n$ as
\begin{align*}
\Omega^n(X,A) &=\prod_{p\in \NN}\smAb(CX_p,\Omega^{*}(-,A)_{p-n}) 
\\
&\cong \prod_{p\in \NN}\smAb\left(CX_p,\prod_{j-i=p-n}\Omega^{i}\otimes A_j\right) 
\\
&\cong \prod_{p\in \NN}\prod_{j-i=p-n}\Omega^i(X_p)\otimes A_{j}
\\
&=\prod_p\prod_j\Omega^{j-p+n}(X_p)\otimes A_j,
\end{align*}
with differential given by 
$$
d(\omega\otimes a)=d_{\rm dR}\omega\otimes a-(-1)^n\delta \omega\otimes a, \quad \delta=\sum_{i=0}^{p+1}(-1)^id_i^*,
$$
where $d_i:X_{p+1}\to X_{p}$ denoted the $i$-th face map and $d_i^*$ denotes the corresponding pullback of forms.
\end{lemma}

\begin{example}\label{exampledoublecomplx}
Let $A=\CC$, concentrated in degree 0. In this case, Definition \ref{formsonstacks} gives precisely the totalization of the double complex which in bidgeree $(p,q)$ is the group $\Omega^q(X_p)$ (see \eqref{formsonsmoothsets} for notation). The horizontal differential 
$\delta:\Omega^q(X_p)\to \Omega^q(X_{p+1})$
is the alternating face map differential. The vertical differential is the de Rham differential $d_{\rm dR}:\Omega^q(X_p)\to \Omega^{q+1}(X_p)$. This follows immediately from the calculation after Definition \ref{formsonstacks}, by setting $j=0$ and $A_0=\CC$. 
\end{example}

\begin{remark}\label{procompstacks}
Note that if $A$ is finite dimensional, we have an isomorphism $\Omega^*(X,A)\cong \Omega^*(X)\otimes A$, which follows from the above computation by observing that there is a finite set of $j$'s indexing non vanishing degrees and each $A_j$ is finitely generated. If $A$ is infinite dimensional, we instead obtain the pro completed tensor product. The two are not isomorphic for arbitrary stacks. 
\end{remark}

We conclude this section with a discussion of basic differential forms on smooth stacks, which will be used in the construction of the differential cohomology hexagon diagram.

\begin{definition}\label{basic}
Let $X\in \sm\mathscr{S}$. Let $A$ be a graded $\CC$-algebra of finite type. We define the complex of basic forms on $X$ as the equalizer 
$$\Omega^*(X,A)_{bas}:=\lim\left\{\xymatrix{
\Omega^*(X_0,A)\ar@<.1cm>[r]^-{d_0^*}\ar@<-.1cm>[r]_-{d_1^*}  & \Omega^*(X_1,A)}\right\}$$
We say that that a basic form $\omega$ is closed if $d\omega=0$, where $d$ is the differential inherited from $\Omega^*(-,A)$. We denote the group of basic closed forms by $\Omega^*(X,A)_{bas,cl}$.
\end{definition}

When $M$ is a smooth manifold equipped with a $G$-action, applying the previous definition to the action groupoid $M\rtimes G$ agrees with the usual notion of basic form from equivariant de Rham theory. Indeed, any form in the equalizer is manifestly $G$-invariant. For any $\xi\in \mathfrak{g}$, any form in the equalizer is also annihilated by contraction with the induced vector field $\xi^{\sharp}\in \Gamma(M,TM)$, which follows by observing that the induced vector field $\xi^{\sharp}$ on $G\times M$ (with $G$ acting on the first factor) is given by  $\xi^{\sharp}(g,x)=(g\xi,0)$ and this is mapped to $\xi^{\sharp}$ by the differential of the action. Hence, the differential of $p$ maps this vector field to zero and $a^*i_{\xi^{\sharp}}\omega=i_{\xi^{\sharp}}a^*\omega=i_{\xi^{\sharp}}p^*\omega=0$.

The following proposition shows that taking derived basic forms on a stack agrees with the strict notion defined above.

\begin{proposition}\label{basicclformsderived}
Let $X\in \sm\mathscr{S}$. Let $A$ be a graded $\CC$-algebra of finite type. Let 
$$\Omega^n_{cl}(-,A):=Z_0\Omega^*(-,A[n]),$$
where $A[n]$ is shifted up in degree by $n$ and $Z_0$ denotes the subobject of cycles in degree 0. 
Let $\mathcal{U}\to X$ be a cofibrant replacement in the local model structure. For all $n\in \NN$, we have an isomorphism 
$$\Omega^n(X,A)_{bas,cl}\overset{\simeq}{\to}H_0\RR\sm\mathscr{C}{\rm h}(C\mathcal{U},\Omega^n_{cl}(-,A)).$$
where on the left we have the group of basic forms (Definition \ref{basic}) and $Z_0$ denotes the group of cycles in degree $0$.
\end{proposition}
\begin{proof}
Since closed differential forms form a sheaf, the smooth abelian group $\Omega_{cl}^n(-,A)=Z_0\Omega^*(-,A[n])$ is fibrant in the local projective structure of Theorem \ref{simplicialpreshvs}, with ${\sf V}=\mathscr{C}{\rm h}_{\geq 0}$. Let $w:\mathcal{U}\to X$ be a cofibrant replacement of $X$ in the projective model structure on $\sm\sset$, which is also a cofibrant replacement in the local projective model structure. Since $C$ sends objectwise weak equivalences to objectwise quasi-isomorphisms, $w$ induces an isomorphism on homology presheaves
$$ H_0(w): H_0(C\mathcal{U})\overset{\cong}{\to} H_0(CX).$$
Since $\Omega^n_{cl}(-,A)$ just a sheaf of abelian groups, regarded as a complex concentrated in degree zero, the map $H_0(w)$ induces an isomorphism 
$$
\sm\mathscr{C}{\rm h}(C\mathcal{U},\Omega^n_{cl}(-,A))\cong \sm\mathscr{A}{\rm b}(H_0(C\mathcal{U}),\Omega^n_{cl}(-,A))\overset{\cong}{\to} \sm\mathscr{A}{\rm b}( H_0(CX),\Omega^n_{cl}(-,A)).
$$
Since the derived mapping chain complex $\sm\mathscr{C}{\rm h}(C\mathcal{U},\Omega^n_{cl}(-,A))$ is independent (up to a zig-zag of weak equivalences) of the cofibrant replacement in the local projective model structure, this isomorphism holds more generally for any cofibrant replacement in the local projective model structure. The right side is easily identified with the equalizer of Definition \ref{basic}.
%
This completes the proof.
\end{proof}


\section{The de Rham theorem for smooth stacks}\label{derhamthmsec}

In this section, we will generalize the {\v C}ech--de Rham theorem of \cite{BSS} to a larger class of smooth stacks (Proposition \ref{derivedforms}). We will begin with some preparation.

\begin{definition}\label{acyc}
Let $S\in \sm\set$ be a smooth set. For $q\in \NN$ and recall the sheaf of abelian groups $\Omega^q$ from Definition \ref{formsdef}. We say that $S$ is \emph{acyclic} for $\Omega^q$ if 
$${\rm Ext}_{\mathscr{A}{\rm b}}^p(\ZZ(S),\Omega^q)\cong 0, \qquad p>0,$$
where $\ZZ:\set\to \mathscr{A}{\rm b}$ denotes the free abelian group functor and ${\rm Ext}_{\mathscr{A}{\rm b}}^p(-,-)$ is the ext functor, defined in (6) of Definition \ref{homalgdefs}. We let $\mathcal{A}{\rm c}_{\Omega}\subset \sm\set$ denote the class of objects that are jointly acyclic for $\Omega^q$, i.e., $S\in \mathcal{A}{\rm c}_{\Omega}$ if and only if $S$ is acyclic for $\Omega^q$, for all $q\in \NN$. 
\end{definition}

\begin{example}\label{smoothman}
Let $M$ be a smooth manifold, regarded as a smooth set by its diffeological space of plots:
$$M:U\mapsto C^{\infty}(U,M)\in \set, \quad U\in \Cart.$$
Then $M$ is acyclic for $\Omega^q$, for any $q\geq 0$. Indeed, in this case we can compute the higher Ext groups by a {\v C}ech resolution of $M$. In more detail, let $\mathcal{U}$ be a good open cover of $M$ (all open sets and intersections are empty or diffeomorphic to $\RR^n$, for some $n$). Then the {\v C}ech nerve of the cover $C(\mathcal{U})$ gives a cofibrant resolution of $M$ in $\sm\mathscr{S}$. Hence, 
$${\rm Ext}^p(\ZZ(M),\Omega^q)\cong H_{\check{C}}^p(\mathcal{U};\Omega^q)$$
where $H_{\check{C}}$ denotes the {\v C}ech cohomology groups with respect to the cover. Since $\Omega^q$ is a fine sheaf, the groups on the right vanish for $p>0$ (By the usual partition of unity argument). 
\end{example}

%
%

Given a simplicial object in $\mathcal{A}{\rm c}_{\Omega}$, i.e., a functor $X:\Delta^{\rm op}\to \mathcal{A}{\rm c}_{\Omega}\subset \smset$, we can regard $X$ as a smooth stack by the canonical isomorphism 
$$\sm\sset=\PSh(\Cart,\PSh(\Delta^{\rm op},\set))\cong \PSh(\Delta^{\rm op},\PSh(\Cart,\set))=\PSh(\Delta,\smset).$$ For such smooth stacks, we have the following.

 \begin{proposition}\label{derivedforms}
Let $A$ be a graded $\CC$-algebra of finite type. Let $X\in \smsset$ and let $\mathcal{U}\to X$ be a cofibrant replacement in the local projective model structure of Theorem \ref{simplicialpreshvs}, with ${\sf V}=\sset$. Let $X$ be a simplicial object in $\mathcal{A}{\rm c}_{\Omega}$, regarded as a smooth stack (as described in the preceding paragraph). 
Then the map $\mathcal{U}\to X$ induces a quasi-isomorphism of complexes
  $$
  \Omega^*(X,A)\overset{\simeq}{\to} \Omega^*(\mathcal{U},A).
  $$
  In other words, the complex $\Omega^*(X,A)$ is already derived.
  \end{proposition}
  \begin{proof}
 By Definition \ref{formsonstacks}, we must show that the map $\mathcal{U}\to X$ induces a quasi-isomorphism of complexes 
$$\sm\mathscr{C}{\rm h}(CX,\Omega^*(-,A))\to \sm\mathscr{C}{\rm h}(C\mathcal{U},\Omega^*(-,A)).$$
Fix a natural number $q>0$. Since the derived hom is invariant with respect to the cofibrant replacement, we can assume that $\mathcal{U}\to X$ is a cofibrant replacement in the projective model structure, since these are also cofibrant replacements in the \emph{local} projective model structure.  We first prove that for all $p>0$, the smooth set obtained by taking the $p$-th simplicial level of $\mathcal{U}$, denoted $\mathcal{U}_p\in \smset$ is acyclic for $\Omega^q$. By the characterization of cofibrant objects in $\sm\sset$ \cite[Corollary 9.4]{Dug}, $\mathcal{U}_p$ is a disjoint union of representables, hence $\ZZ(\mathcal{U}_p)$ is cofibrant in $\sm\mathscr{C}{\rm h}$ (e.g., by the Quillen adjunction of Proposition \ref{DoldKan}). Since $\Omega^q$ is a sheaf of abelian groups, it is fibrant in $\sm\mathscr{C}{\rm h}$. 

From the above cofibrancy and fibrancy conditions, it immediately follows that the enriched hom $\sm\mathscr{C}{\rm h}_{\mathscr{C}{\rm h}}(\ZZ(\mathcal{U}_p),\Omega^q)$ is already derived, hence
 $${\rm Ext}^k(\ZZ(\mathcal{U}_p),\Omega^q)\cong 0\quad k>0.$$
Since $q\geq 0$ was arbitrary, we have $\mathcal{U}_p\in \mathscr{A}{\rm c}_{\Omega}$, for all $p\geq 0$. (Definition \ref{acyc}).

The class of sheaves of abelian groups that are acyclic for $\Omega^q$ is closed under direct sums, since the functor ${\rm Ext}^k(-,-)$ sends sums to products in the first variable, for all $k\geq 0$. Hence, the mapping cone of the objectwise quasi-isomorphism $C\mathcal{U}\to CX$ is levelwise acyclic for $\Omega^q$ and is quasi-isomorphic to $0$. Since $\Omega^q$ preserves exact complexes of acyclics, it follows by the long exact sequence that for any $p>0$ and $q\geq 0$, we have an isomorphism 
\begin{equation}\label{degpiso}
H_{-p}\sm\mathscr{C}{\rm h}(CX,\Omega^q)\to H_{-p}\sm\mathscr{C}{\rm h}(C\mathcal{U},\Omega^q),
\end{equation}
Fix $j\in \NN$ and let $A_j$ denote the degree $j$ component of $A$. Since $A$ is of finite type, $A_j$ is finite dimensional over $\CC$. Consider the complex $\Omega^*(-,A_j[j])$, where $[j]$ denotes the shift by $j$. Fix $n\in \NN$. Consider the map on cohomology of total complexes
\begin{equation}\label{degniso}
H_{-n}\sm\mathscr{C}{\rm h}(CX,\Omega^*(-,A_j[j]))\to H_{-n}\sm\mathscr{C}{\rm h}(C\mathcal{U},\Omega^*(-,A_j[j])).
\end{equation}
The spectral sequence of the double complex in both the source and target converge, since for fixed $n$, there are only finitely many terms on the degree $-n$ diagonal. The isomorphisms \eqref{degpiso} imply that we have an isomorphism on the $E_2$ page. Since we are working over $\CC$, there are no extension problems and so \eqref{degniso} is an isomorphism.  Finally, taking the product over $j$ yields the quasi-isomorphism
 $$\sm\mathscr{C}{\rm h}(CX,\Omega^*(-,A))\to \sm\mathscr{C}{\rm h}(C\mathcal{U},\Omega^*(-,A)).$$
 This completes the proof.
\end{proof}

\begin{definition}\label{derham}
Let $X\in \sm\sset$ be a smooth stack. Let $A$ be a graded $\CC$-algebra of finite type. We define the de Rham cohomology of $X$ with coefficients in $A$ as
$$H^*_{\rm dR}(X;A):=H_{-\ast}(\Omega^*(X,A)).$$
\end{definition}

Next, we define the {\v C}ech cohomology of a smooth stack $X$. 

\begin{definition}\label{cechcoh}
Let $X\in \sm\sset$ be a smooth stack and let $\mathcal{U}\to X$ be a cofibrant replacement in the local projective model structure of Theorem \ref{simplicialpreshvs}. 
We define the {\v C}ech cohomology with coefficients in the sheaf of locally constant $A$-valued functions $\underline{A}$ by 
$$H^*_{\check{C}}(X;\underline{A}):=H_{-\ast}( \sm\mathscr{C}{\rm h}(C\mathcal{U},\underline{A})),$$
where $C$ denotes the alternating face map complex.
\end{definition}

\begin{example}
Let $M$ be a smooth manifold, regarded as a smooth set via its diffeological space of plots (as in Example \ref{smoothman}). Let $\{U_i\to M\}_{i\in I}$ be a good open cover of $M$. Let $C(\{U_i\})$ denote the {\v C}ech nerve of the cover (Definition \ref{cechnerve}). Then by \cite{Dugger}, the canonical map $C(\{U_i\})\to M$ is a cofibrant replacement in the local projective model structure. In this case, a direct computation shows that the complex
$\sm\mathscr{C}{\rm h}_{\mathscr{C}{\rm h}}(CC(\{U_i\}),\underline{A})$
is precisely the {\v C}ech complex of the cover with coefficients in $A$, graded in negative degrees. Hence the cohomology in Definition \ref{cechcoh} coincides with the {\v C}ech cohomology of the cover. 

\end{example}

\begin{remark}\label{ringstruct}
All the cohomology theories defined so far admit canonical ring structures induced from the graded commutative algebra structure on $A$ in the usual way. More precisely, given any smooth stack $X$ with cofibrant replacment $\mathcal{U}\to X$ and any fibrant object $\mathcal{A}\in \sm\mathscr{C}{\rm h}$ that is a presheaf of differential graded algebras, we can form the composition 
\begin{align*}
\sm\mathscr{C}{\rm h}(C\mathcal{U},\mathcal{A})\otimes \sm\mathscr{C}{\rm h}(C\mathcal{U},\mathcal{A}) &\xrightarrow{(-)\otimes (-)} \sm\mathscr{C}{\rm h}(C\mathcal{U}\otimes C\mathcal{U}, \mathcal{A}\otimes \mathcal{A})
\\
&\xrightarrow{\mu} \sm\mathscr{C}{\rm h}(C\mathcal{U}\otimes C\mathcal{U}, \mathcal{A})
\\
&\xrightarrow{D_{C\mathcal{U}}} \sm\mathscr{C}{\rm h}(C\mathcal{U},\mathcal{A}),
\end{align*}
where the first map is given by the $\mathscr{C}{\rm h}$-enriched monoidal structure, the map $\mu$ is given by the algebra structure on $\mathcal{A}$ and the map $D_{C\mathcal{U}}$ is the Alexander--Whitney diagonal. Precomposing the induced map on homology with the canonical map from the tensor product of homology to the homology of the tensor product (in ordinary chain complexes), yields the cup product structure. 

As in the case of ordinary cohomology with coefficients in a graded-commutative ring, if $\mathcal{A}$ is a presheaf of differential graded-commutative algebras, then cohomology with these coefficients forms a graded-commutative ring. 
\end{remark}
The following proposition is a generalized version of the {\v C}ech--de Rham theorem for levelwise acyclic smooth stacks.

\begin{proposition}\label{cechderhamthm}
Let $X\in \sm\sset$ be a smooth stack whose simplicial levels are in $\mathcal{A}{\rm c}_{\Omega}$. Let $A$ be a graded $\CC$-algebra of finite type. Then we have an isomorphism of graded rings
$$H^*_{\rm dR}(X;A)\cong H_{\check{C}}^*(X;A).$$
\end{proposition}
\begin{proof}
Recall that we are working over the category $\Cart$ of cartesian spaces. Since objects of $\Cart$ are contractible, the Poincar\'e lemma implies that the inclusion $\underline{A}\into \Omega^*(-,A)$ is an objectwise quasi-isomorphism of sheaves of chain complexes. Let $\mathcal{U}\to X$ be a cofibrant replacement in the projective model structure. By Proposition \ref{normchain}, $C\mathcal{U}$ is cofibrant in the projective model structure on $\sm\mathscr{C}{\rm h}$ and the induced map 
\begin{equation}\label{derivedcechderham}\sm\mathscr{C}{\rm h}(C\mathcal{U},\underline{A})\to \sm\mathscr{C}{\rm h}(C\mathcal{U},\Omega^*(-,A))=\Omega^*(\mathcal{U},A)
\end{equation}
is also a quasi-isomorphism. By Proposition \ref{derivedforms}, we have a quasi-isomorphism 
$\Omega^*(X,A)\to \Omega^*(\mathcal{U},A)$, hence  an isomorphism on cohomology. 

Since the inclusion $\underline{A}\into \Omega^*(-,A)$ is a map of presheaves of differentially graded algebras, where $A$ is endowed with the trivial differential, it follows that the induced map on cohomology is a map of graded rings, by Remark \ref{ringstruct}.
\end{proof}

As a corollary, we reproduce the expected de Rham theorem with coefficients for simplicial manifolds. 
\begin{corollary}\label{simpmans}
The {\v C}ech--de Rham theorem holds for simplicial manifolds.
\end{corollary}
\begin{proof}
By Example \ref{smoothman}, smooth manifolds are in $\mathscr{A}{\rm c}_{\Omega}$. Hence, simplicial manifolds satisfy the hypothesis of Proposition \ref{cechderhamthm}.
\end{proof}

We now turn our attention to the singular cohomology of smooth stacks. We begin with some definitions
\begin{definition}\label{extsimp}
We define the \emph{extended $n$-simplex} as the object in $\Cart$ (Definition \ref{cart}) given by 
$$\Delta^n_e=\{(t_0,\hdots,t_n)\in \RR^{n+1}:\sum t_i=1\}\subset \RR^{n+1}.$$
We define coface and codegeneracy maps between extended $n$-simplices in the usual way, by
\begin{equation}\label{coface}
d^i:\Delta^n_{e}\to \Delta^{n+1}_e, \quad d_i(t_0,\hdots,t_n)=(t_0,\hdots ,0, \hdots ,t_{n}),
\end{equation}
and
\begin{equation}\label{codegen}
s^j:\Delta^n_e\to \Delta^{n-1}_e, \quad s^j(t_0,\hdots, t_n)=(t_0,\hdots,t_j+t_{j+1},\hdots t_n),
\end{equation}
where $0$ in the formula for $d^i$ occurs as the $i$-th coordinate.
\end{definition}
\begin{definition}\label{singcoh}
Let $X\in \sm\sset$ be a smooth stack. We define the \emph{smooth singular simplicial set of $X$}, denoted $\sing X$ as the diagonal of the bisimplicial set 
$$
([m],[n])\mapsto X_m(\Delta^n_{e}),
$$
where the face and degeneracy maps in the $[n]$-direction are induced by \eqref{coface} and \eqref{codegen}. 

Let $A$ be a graded ring of finite type. We define the \emph{smooth singular cohomology of $X$ with coefficients in $A$} as
$$H^*_{\sing}(X;A):=H_{-\ast}\mathscr{C}{\rm h}(C\sing X, A).$$

\end{definition}

\begin{example}
Let $M$ be a smooth manifold, regarded as a smooth stack as in Example \ref{smoothman}. Then $\sing M$ is the simplicial set whose $n$-th level is given by the set $C^{\infty}(\Delta^n_e,M).$ The resulting simplicial set can be shown to be weakly equivalent to the usual singular simplicial set of $M$, using the Whitney approximation theorem. In this case, Definition \ref{singcoh} yields the usual singular cohomology of $M$ with coefficients in $A$. 
\end{example}
The following theorem is a corollary of the work of Pavlov \cite{Pavlov} on the smooth Oka principle. 

\begin{theorem}\label{pavsthm}
Let $X\in \sm\sset$ be a smooth stack. Then we have an isomorphism 
$$H^*_{\sing}(X;A)\cong H^*_{\check{C}}(X;A).$$
\end{theorem}
\begin{proof}
Recall the Quillen adjunction $|-|\dashv \lconst$ in Proposition \ref{cohesive}. By \cite[Proposition 12.10]{Pavlov}, the inclusion functor $\Delta\into \Cart$ is homotopy initial. Hence, taking opposites, the inclusion $\Delta^{\rm op}\to \Cart^{\rm op}$ is homotopy final. By definition, this means that the homotopy colimit of an object $X\in \sm\mathscr{S}=\PSh(\Cart,\sset)$ over $\Cart^{\rm op}$ can be computed by first restricting along the inclusion $\Delta^{\rm op}\into \Cart^{\rm op}$ and then taking the homotopy colimit. By definition, the left derived functor of $|-|$ is the homotopy colimit functor over $\Cart^{\rm op}$ (Proposition \ref{cohesive}). Hence, we have a weak equivalence
$$\mathbb{L}|X|=\hocolim_{U\in \Cart^{\rm op}}X(U)\simeq \hocolim_{[n]\in \Delta^{\rm op}}X(\Delta^n_e).$$
On the other hand, the homotopy colimit on the right can be computed as the diagonal of the bisimplicial set of Definition \ref{singcoh} (see e.g., \cite[Theorem 3.6]{Isaacson}). Let $n\in \ZZ$ and let $A\mapsto A[n]$ denote the $n$-fold shift functor (Definition \ref{homalgdefs}). 
Using Proposition \ref{normchain}, along with the Quillen adjunction $|-|\dashv \lconst$ (Proposition \ref{cohesive}) and the fact that the normalized Moore functor is left Quillen by Proposition \ref{DoldKan}, we have a string of weak equivalences of derived enriched homs
\begin{align*}
\RR\sm\mathscr{C}{\rm h}_{\geq 0}(C\mathcal{U},\underline{A}) &\simeq  \RR\mathscr{C}{\rm h}_{\geq 0}(N\mathcal{U},\underline{A})
\\
&\simeq \RR\mathscr{C}{\rm h}_{\geq 0}(\mathbb{L} N X, \underline{A})
\\
&\simeq \RR\mathscr{C}{\rm h}_{\geq 0}\left(\hocolim_{U\in \Cart}\mathbb{L} N X(U), A\right)
\\
&\simeq \RR\mathscr{C}{\rm h}_{\geq 0}\left(\mathbb{L} N\left(\hocolim_{U\in \Cart^{\rm op}} X(U)\right), A\right)
\\
&\simeq \RR\mathscr{C}{\rm h}_{\geq 0}\left(N\left(\hocolim_{[n]\in \Delta^{\rm op}} X(\Delta^n_e)\right), A\right)
\\
&\simeq \RR\mathscr{C}{\rm h}_{\geq 0}\left( N \sing X, A\right)
\\
&\simeq \RR\mathscr{C}{\rm h}_{\geq 0}\left( C \sing X, A\right)
\end{align*}
Here we have used that all objects in simplicial sets are cofibrant to remove left derived $\mathbb{L}$ in the 5th line. Taking cohomology on both sides yields the claim. 

\end{proof}

\begin{definition}\label{geomeq}
Let $X,Y\in \smsset$ and let $f:X\to Y$ be a map. We say that $f$ is a \emph{geometric equivalence} if the induced map 
$$\sing f:\sing X\to \sing Y$$
(Definition \ref{singcoh}) is a weak equivalence of simplicial sets.
\end{definition}

We are now summarize the results in this section in the following theorem, which relates the {\v C}ech, smooth singular, and de Rham cohomology for certain smooth stacks.

\begin{theorem}\label{masterthm}
Let $X$ and $Y$ be smooth stacks and let $f:Y\to X$ be a geometric equivalence (Definition \ref{geomeq}). If $A$ is a graded ring of finite type, we have isomorphisms
$$H^*_{\check{C}}(Y;A)\cong H^*_{\sing}(Y;A)\cong H^*_{\sing}(X;A).$$
If $A$ is a graded $\CC$-algebra of finite type and $X$ is a simplicial object in $\mathcal{A}{\rm c}_{\Omega}$, i.e., levelwise acyclic for $\Omega^q$, for all $q\geq 0$, then we have isomorphisms of graded rings 
$$H^*_{\check{C}}(Y;A)\cong H^*_{\sing}(Y;A) \cong  H_{\sing}(X;A)\cong H^*_{\rm dR}(X;A)$$
\end{theorem}
\begin{proof}
In both cases, the isomorphism $H^*_{\sing}(Y;A)\cong H^*_{\check{C}}(Y;A)$ is just a restatement of Theorem \ref{pavsthm}. By definition of geometric equivalence, we have a weak equivalence $\sing f: \sing Y\to \sing X$, which induces an isomorphism $H^*_{\sing}(Y;A)\cong H^*_{\sing}(X;A)$. In the case where $A$ is a graded $\CC$-algebra and $X$ is a simplicial object in $\mathcal{A}{\rm c}_{\Omega}$, Proposition \ref{cechderhamthm} gives an isomorphism $H^*_{\check{C}}(X;A)\cong H^*_{\rm dR}(X;A)$. This completes the proof.
\end{proof}

\section{The differential cohomology of smooth stacks}\label{diffcohsec}
We are ready to define the differential cohomology of a smooth stack. We first recall some basic definitions. Let $A$ be a graded ring of finite type. Assume that $A$ is levelwise torsion free (as a $\ZZ$-module). The exponential sequence $\ZZ \into \CC\to \CC^{\times}$ induces an exact sequence of graded $A$-modules
$$0\to A\overset{i}{\to} A\otimes_{\ZZ}\CC\xrightarrow{\rm exp}A\otimes_{\ZZ} \CC^{\times}\to 0$$
and hence a long homotopy fiber/cofiber sequence 
\begin{equation}\label{bockstien}
\hdots \to C(i)[n-1]\overset{\beta}{\to} A[n]\overset{i}{\to} A\otimes_{\ZZ}\CC[n]\to C(i)[n]\overset{\beta}{\to} A[n+1]\to \hdots 
\end{equation}
where $C(i)$ denotes the mapping cone of $i:A\to A\otimes_{\ZZ}\CC$, which is quasi-isomorphic to $A\otimes_{\ZZ} \CC^{\times}$. 
The map $\beta$ is the Bockstein map. It induces a natural map on cohomology with coefficients in $A$: $\beta:H^*(-;A\otimes_{\ZZ}\CC^{\times})\to H^{*+1}(-;A)$. 

Following \cite{Bunke} in the case where $A=\ZZ$, we have the following definition.

\begin{definition}\label{delignecmplx}
Let $A$ be a graded ring of finite type that is levelwise torsion free (as a $\ZZ$-module). Let $n\in \NN$. Consider the morphisms in $\sm\mathscr{C}{\rm h}$ given by 
$$
c:\underline{A}[n]\to \Omega^*(-,A[n]), \quad i:Z_0\Omega^*(-,A[n])\to \Omega^*(-,A[n]),
$$
where $c$ tensors with $\CC$ and then includes into forms as locally constant functions, and $i$ is the inclusion of cycles in degree $0$. Consider the induced map 
\begin{equation}\label{mapconedeligne}
c-i:\underline{A}[n]\oplus Z_0\Omega^*(-,A[n])\to \Omega^*(-,A[n]).
\end{equation}
 We define the \emph{Deligne complex with coefficients in $A$} as the shifted mapping cone of \eqref{mapconedeligne}:
 $$\mathcal{D}_{A}(n):=C(c-i)[-1].$$
 We denote the canonical projections by 
 $$\mathcal{I}:\mathcal{D}_{A}(n)\to \underline{A}[n], \quad \mathcal{R}:\mathcal{D}_{A}(n)\to Z_0\Omega^*(-,A[n]).$$ We call $\mathcal{R}$ the \emph{curvature map} and $\mathcal{I}$ the \emph{fogetful map}.
\end{definition}
\begin{definition}\label{diffcoh}
Let $X\in \sm\mathscr{S}$. Let $\mathcal{U}\to X$ be a cofibrant replacement in $\smsset$. We define the \emph{differential cohomology with coefficients in $A$} as 
$$\widehat{H}^{n}(X;A):=H_{0}\mathscr{C}{\rm h}(C\mathcal{U},\mathcal{D}_{A}(n)).$$
\end{definition}

As in the case of ordinary Deligne cohomology, there are multiplication maps
\begin{equation}\label{multmapsdeligne}
\mu:\mathcal{D}_{A}(n)\otimes \mathcal{D}_{A}(m)\to \mathcal{D}_{A}(n+m)
\end{equation}
that are compatible with the wedge product of forms and the cup product on cohomology, up to chain homotopy: one can obtain $\mu$ using the universal property of the homotopy pullback, induced by the wedge product of forms and product on $A$ (see \cite[Section 3.4]{Bunke} for the case when $A=\ZZ$). For any smooth stack $X\in \sm\sset$, the product $\mu$ turns the graded abelian group $\widehat{H}^\ast(X, A)$ into a graded ring via the composition 
\begin{align*}
[C\mathcal{U},\mathcal{D}_{N}(n)]\times [C\mathcal{U},\mathcal{D}_A(m)] &\xrightarrow{(-)\otimes (-)} [C\mathcal{U}\otimes C\mathcal{U}, \mathcal{D}_A(n)\otimes \mathcal{D}_{A}(n)]
\\
&\xrightarrow{\mu} [C\mathcal{U}\otimes C\mathcal{U}, \mathcal{D}_{A}(n+m)]
\\
&\xrightarrow{D_{C\mathcal{U}}} [C\mathcal{U},\mathcal{D}_{A}(n+m)],
\end{align*}
where $\mathcal{U}\to X$ is a cofibrant replacement, $D_{C\mathcal{U}}$ is the Alexander--Whitney diagonal 
$$D_{\mathcal{U}}:C\mathcal{U}\overset{C(\Delta)}{\to} C(\mathcal{U}\times \mathcal{U})\overset{AW}{\to} C\mathcal{U}\otimes C\mathcal{U},$$
and $[-,-]$ denotes the set of maps in the homotopy category.

\begin{lemma}\label{Thefiberlem}
Let $A$ be a graded ring of finite type that is torsion free in each degree (as a $\ZZ$-module). Recall the sheaf $\Omega^n_{cl}(-,A)$, defined in Proposition \ref{basicclformsderived}. We have a diagram in $\sm\mathscr{C}{\rm h}$
\begin{equation}\label{fiberdiag}
\xymatrix{
\mathcal{K}(n) \ar[d] \ar[r] & \mathcal{H}(n)\ar[d] &
\\
\mathcal{F}(n)\ar[r] \ar[d]^-{\simeq} &\mathcal{D}_{A}(n)\ar[r]^-{\mathcal{R}}\ar[d]^-{\mathcal{I}} & \Omega^n_{cl}(-,A)[0]\ar[d]
\\
\mathcal{G}\ar[r]&\underline{A}[n]\ar[r] & \Omega^*(-,A[n]),
}
\end{equation}
where:
\begin{enumerate}
\item both the upper left square and bottom right square are homotopy cartesian;
\item the center vertical composition and both horizontal compositions are homotopy fiber sequences;
\item the lower left vertical map is a quasi-isomorphism;
\item the canonical map $\mathcal{G}\to \underline{A}[n]$ is weakly equivalent to the Bockstein map 
$$\underline{\beta}:\underline{C(i)}[n-1]\to \underline{A}[n],$$
 obtained by applying the constant sheaf functor to $\beta$ in \eqref{bockstien};
\item the left vertical composition $\mathcal{K}\to \mathcal{G}$ is weakly equivalent to the map 
$$ \underline{A\otimes_{\ZZ}\CC}[n-1]\to \underline{C(i)}[n-1]$$ 
obtained by applying the constant sheaf functor to the corresponding map in \eqref{bockstien}.
\end{enumerate}
\end{lemma}
\begin{proof}
There is nothing to prove for (2), since we define $\mathcal{F}(n)$, $\mathcal{G}(n)$ and $\mathcal{H}(n)$ to be the homotopy fibers of the respective maps. For (1), the upper left square is a homotopy pullback by definition. It remains to show that the bottom right square is a homotopy pullback. Since homotopy pullbacks of fibrant objects can be computed by the shifted mapping cone (Lemma \ref{hopullchains}), the claim will follow provided that the three objects $\Omega^*(-,A[n])$, $\underline{A}[n]$, and $Z_0\Omega^*(-,A[n])$ are all fibrant in the local projective model structure. By the descent criterion in (1) of Theorem \ref{preshvschain} and the comparison \eqref{nervemaps}, an object $X\in \sm\mathscr{C}{\rm h}$ is fibrant if it is projectively fibrant and if for every {\v C}ech nerve map $C(\{U_a\})\to U$ from Definition \ref{cechnerve}, the induced map 
\begin{equation}\label{fibrantforms}
\RR\mathscr{C}{\rm h}(NU,X)\to \RR\mathscr{C}{\rm h}(NC(\{U_a\}),X)
\end{equation}
is a quasi-isomorphism in $\mathscr{C}{\rm h}$, where the derived functors are taken in the projective model structure. Since all objects are fibrant, it suffices just to verify that $X$ is local, i.e., that \eqref{fibrantforms} is a weak equivalence. Since both $NC(\{U_a\})$ and $NU$ are cofibrant and all objects are fibrant, the mapping chain complexes in \eqref{fibrantforms} are already derived. Since $X=Z_0\Omega^*(-,A)$ is an ordinary sheaf of abelian groups, it is local. For $X=\Omega^*(-,A)$, we have that $C(\{U_a\})\to U$ is a local weak equivalence between cofibrant objects in $\sm\sset$. The canonical inclusion $NC(\{U_{\alpha}\})\into CC(\{U_{\alpha}\})$ is a weak equivalence between cofibrant objects (Proposition \ref{normchain}). The complex $\mathscr{C}{\rm h}(CC(\{U_a\}),X)$ is precisely the de Rham complex $\Omega^*(\mathcal{U},A)$ appearing in Proposition \ref{derivedforms}, with $\mathcal{U}=C(\{U_a\})$ (by Definition \ref{formsonstacks}). Since $U\in \Cart$ is a smooth manifold, Proposition \ref{derivedforms} applies (see Corollary \ref{simpmans}), which yields precisely the quasi-isomorphism \eqref{fibrantforms} with $N$ replaced by $C$. Then precomposing the target of \eqref{fibrantforms} with the quasi-isomorphism $NC(\{U_{\alpha}\})\into CC(\{U_{\alpha}\})$ yields a commutative triangle (since $NU=CU$) where all three maps are quasi-isomorphisms (by 2-out-of-3). Hence \eqref{fibrantforms} is a quasi-isomorphism. Finally, for $X=\underline{A}[n]$ the claim follows from the fact that since $U\in \Cart$ is contractible, the {\v C}ech cohomology with coefficients in $A[n]$ is equal to just $A[n]$ (as a graded ring). Hence, the map given by replacing $N$ by $C$ in \eqref{fibrantforms} is a quasi-isomorphism.  As in the previous case, this yields the quasi-isomorphism \eqref{fibrantforms} by precomposing with the inclusion of normalized chains. This completes the proof that the square in \eqref{fiberdiag} is homotopy cartesian. The upper left square is homotopy cartesian by de

For (3), the model category $\sm\mathscr{C}{\rm h}$ of Theorem \ref{preshvschain} is a stable model category in the sense of \cite[Definition 7.1.1]{Hovey}, since it is pointed by the $0$-complex and the suspension functor $\Sigma:{\rm Ho}\mathscr{C}{\rm h}\to {\rm Ho}\mathscr{C}{\rm h}$ is just the shift functor $X\mapsto X[1]$. Hence, it follows from \cite[Remark 7.1.12]{Hovey} \footnote{The statement about homotopy fibers only appears in the corrected version from 2007.} that the lower right square in \eqref{fiberdiag} is homotopy cartesian if and only if the induced map on homotopy fibers is a quasi-isomorphism. Since we have already proved that the square is homotopy cartesian, it follows that the map $\mathcal{F}\to \mathcal{G}$ is a quasi-isomorphism.

For (4), the homotopy fiber of the map $\underline{A}[n]\to \Omega^*(-,A[n])$ can be computed as follows. By the Poincar\'e lemma, the inclusion $\underline{A\otimes_{\ZZ}\CC}[n]\to \Omega^*(-,A[n])$ is a quasi-isomorphism of sheaves of complexes. Hence the map $\underline{A}[n]\to \Omega^*(-,A[n])$ is quasi-isomorphic to the complexification map $c:\underline{A}[n]\to \underline{A}\otimes_{\ZZ}\CC[n]$ and the homotopy fiber of the latter map produces the Bockstein \eqref{bockstien}.

For (5), we rearrange the diagram to obtain the composition of homotopy pullback squares, 
$$
\xymatrix{
\mathcal{K}\ar[r]\ar[d] & \mathcal{H}\ar[r]\ar[d] & 0\ar[d]
\\
\mathcal{F}\ar[r] & \mathcal{D}_{A}(n)\ar[r]^-{\mathcal{I}} & \underline{A}[n]
}
$$  
 Since bottom composition $\mathcal{F}\to \underline{A}[n]$ is weakly equivalent to $\beta$, by (4), and the outer square is a homotopy pullback, it follows from the homotopy fiber sequence \eqref{bockstien} that the map $\mathcal{K}\to \mathcal{F}\to \mathcal{G}$ is weakly equivalent to the map $\underline{A\otimes_{\ZZ}\CC}[n-1]\to \underline{C(i)}[n-1]$, as claimed. 
\end{proof}

The previous lemma immediately gives rise to a differential cohomology hexagon for smooth stacks. 
\begin{theorem}\label{cohfiberdiag}
Let $A$ be a graded ring of finite type that is torsion free in each degree. Let $X\in \sm\sset$, then we have a commutative diagram of graded $A$-modules
\begin{equation}\label{fiberdiag2}
\xymatrix@C=.1cm{
 &[X,\mathcal{H}(\ast)]\ar[rr]^-{d} \ar[dr]^-{a} &  & \Omega^*_{cl,bas}(X,A)\ar[dr]^-{q} &
\\ 
 H^{*-1}_{\check{C}}(X,A\otimes_{\ZZ}\CC)\ar[dr]\ar[ru] & &\widehat{H}^*(X;A)\ar[dr]^-{\mathcal{I}}\ar[ru]^-{\mathcal{R}} && H^*_{\check{C}}(X;A\otimes_{\ZZ} \CC)
\\
&H^{*-1}_{\check{C}}(X,A\otimes_{\ZZ}\CC^{\times})\ar[rr]^-{\beta}\ar@{^{(}->}[ru]^-{j} &&H_{\check{C}}^*(X;A)\ar[ru]^-{c} & 
}
\end{equation}
where:
\begin{itemize}
\item the map $j$ is obtained by inverting the bottom left vertical arrow in \eqref{fiberdiag} at the level of cohomology and composing with the center left horizontal arrow in \eqref{fiberdiag};
\item the map $c$ is induced by the complexification map;
\item the map $q$ is the map on {\v C}ech cohomology induced by the inclusion 
$Z_0\Omega^*(-,A)\into \Omega^*(-,A)$.
\end{itemize}
Moreover:
\begin{enumerate}
\item the right square square is a diagram of graded $A$-algebras;
\item the two diagonal sequences are exact;
\item the outer top and bottom squences are exact; 
\item $j$ is injective;
\item The $A$-module $[X,\mathcal{H}(\ast)]$ fits into an exact sequence 
$$
H^{\ast-1}_{\check{C}}(X;A)\to [X,\mathcal{H}(\ast)]\to  \widehat{H}^{*}_{\check{C}}(X,A)\overset{\mathcal{I}}{\to} H^*_{\check{C}}(X;A)
$$ 
\item The canonical map 
$$(\mathcal{I},\mathcal{R}):\widehat{H}^*(X;A)\to H^*_{\check{C}}(X;A)\times_{H^*_{\check{C}}(X;A\otimes_{\ZZ}\CC)}\Omega^*_{cl,bas}(X,A)$$
is surjective. In particular, the map $\mathcal{R}$ surjects onto the subgroup of closed basic forms $\omega$ such that $q(\omega)\in {\rm Im}(c)$.
\end{enumerate}

\end{theorem}
\begin{proof}
Consider the diagram \eqref{fiberdiag} as a diagram in the homotopy category $\Ho \sm\mathscr{C}{\rm h}$ and apply the functor $[X,-]$ to \eqref{fiberdiag}, where $[-,-]$ denotes the set of maps in the homotopy category.  and the top and bottom homotopy fiber sequences in \eqref{fiberdiag}. This produces the desired diagram. We identify the top right corner with basic forms via Proposition \ref{basicclformsderived}. We identify the bottom right corner via the quasi-isomorphism \eqref{derivedcechderham} in the proof of Proposition \ref{cechderhamthm}.

Property (1) follows immediately from the fact that the projections $\mathcal{R}$ and $\mathcal{I}$ in Definition \ref{delignecmplx} commute with the multiplication maps \eqref{multmapsdeligne} up to chain homotopy. Property (2) follows center horizontal and vertical homotopy fiber sequences in \eqref{fiberdiag}. Property (3) follows the Bockstein sequence \eqref{bockstien} and the pasting of homotopy pullback squares in Lemma \ref{Thefiberlem}:
$$
\xymatrix{
\mathcal{K}\ar[r]\ar[d] & \mathcal{H}\ar[d] 
\\
\mathcal{F}\ar[r]\ar[d]  & \mathcal{D}_{A}(n)\ar[d] 
\\
0\ar[r] & \Omega^*_{cl}(-,A)[0],
}
$$  
and the fact that $\mathcal{K}$ is weakly equivalent to $\underline{A\otimes_{\ZZ}\CC}[n-1]$ by (5) of Lemma \ref{Thefiberlem}. 
For (4), the map $j$ is an injection since by the long exact sequence associated to the top fiber sequence in Lemma \ref{Thefiberlem}, the kernel is the image of a map with domain
$$H_{\check{C}}^{-1}(X,\Omega^*_{cl}(-,A))\cong H^{0}_{\check{C}}(X,\Omega^*_{cl}(-,A)[-1]).$$
The right group vanishes since the complex $C\mathcal{U}$ (with $\mathcal{U}$ a cofibrant replacement) is concentrated in positive degrees, while $\Omega^*_{cl}(-,A)[-1]$ is concentrated in negative degrees. Property (5) follows again from the center vertical fiber sequence in \ref{Thefiberlem}, where we have made the connecting homomorphism explicit.  

Property (6) follows from a general elementary result about model categories: for any homotopy pullback diagram
$$
\xymatrix{
A\ar[r]\ar[d] & B\ar[d]^-{g}
\\
C\ar[r]_-{f} & D
}
$$
 and any object $X$, the canonical map 
$$[X,A]\to [X,C]\times_{[X,D]}[X,B]$$
is always surjective. Indeed, using a Reedy fibrant replacement on cospan diagrams (as in the proof of Lemma \ref{hopullchains}), We can assume that $C$,$D$ and $B$ are fibrant and that $B\to D$ is a fibration. Then the homotopy pullback is given by the strict pullback. For $X$ cofibrant and a compatible pair of represented by $u:X\to B$ and $v:X\to C$, choose a left homotopy $h:X\times I\to D$ such that $h_0=gu$ and $h_1=fv$. The inclusion $i_0:X\into X\times I$ into the cylinder object is a trivial cofibration, so there is a lift $h':X\times I\to B$ such that $h'_0=gu$. Let $w=h'_1$. Then $gw=fv$ so that pair $(w,v)$ gives a map $r:X\to A$ whose class maps to the given pair. 

Applying this to the homotopy pullback square in the bottom right of Lemma \ref{Thefiberlem}, we see that the canonical  map 
$$\widehat{H}^*(X;A)\to H^*_{\check{C}}(X;A)\times_{H^*_{\check{C}}(X;A\otimes_{\ZZ}\CC)}\Omega^*_{cl,bas}(X,A)$$ is surjective. The image of the projection of the fiber product onto the $\Omega^*_{cl,bas}(X,A)$ factor is precisely what is described in (6).

\end{proof}

\begin{remark}
The corner labeled by $[X,\mathcal{H}(\ast)]$ in Theorem \ref{cohfiberdiag} can be computed in terms of a cofibrant resultion $\mathcal{U}\to X$ and $A$-valued differential forms on $\mathcal{U}$. However, in constrast to the case of ordinary smooth manifolds, this group appears to be difficult to compute in practice. The reason for this is that they involve negative degree Ext terms (in homological grading) of the form ${\rm Ext}^{-i}(CX ,\Omega^q)$. If $X$ is a smooth manifold, then these groups vanish by the usual partition of unity argument. For general stacks, these groups may be nonvanishing and must be computed using a {\v C}ech resolution of $X$. For our purposes, the exact sequence in (5) of Theorem \ref{cohfiberdiag} will be sufficient for computations.
\end{remark}

\begin{remark}
If $A=\ZZ$ concentrated in degree $0$ and $X=M$ is a smooth manifold, then the hexagon \eqref{fiberdiag2} reduces to the usual differential cohomology hexagon of the manifold. This follows immediately from the fact that the complex $\mathcal{D}_{A}(n)$ reduces to the usual smooth Deligne complex by construction. In particular, we have an identification $[X,\mathcal{H}(\ast)]=\Omega^{\ast-1}(M)/{\rm im}(d)$ in this case. 
\end{remark}

\section{Applications}\label{apps}

In this section, we will discuss two related applications of Theorem \ref{cohfiberdiag}. The first application is to equivariant differential cohomology. One goal in this section is to construct a new model for equivariant Differential cohomology, which might be thought of as the analogue of the Borel equivariant version for differential cohomology.  We will show that of $M$ is a smooth manifold acted upon by a Lie group $G$, then the equivariant differential cohomology can be defined as the \emph{ordinary} differential cohomology of the homotopy orbit stack $M/\!/G$, as well as its counterpart which includes connections $M\times \Omega^1(-;\mathfrak{g})/\!/G$. The two versions yield models which closely resemble known construction of equivariant differential cohomology: Gomi's model in the first case \cite{Gomi} and K\"ubel and Thom's model in the second case \cite{KT}.

The second application is a computation of the differential cohomology ring of the moduli stack of principal $G$-bundles $\mathbf{B}G$ and principal $G$-bundles with connection $\mathbf{B}_{\nabla}G$. We obtain these results by examining the special case of the moduli stacks mentioned above, with $M=\ast$. 

\subsection{Basic equivariant differential cohomology}
Let $A=\ZZ$, concentrated in degree 0. Let $G$ be any Lie group acting on a smooth manifold $M$. Consider both $M$ and $G$ as a smooth simplicial sets via their diffeological space of plots. The $G$ action on $M$ induces an action of group object $G$ in smooth simplicial sets on $M$. Let $M/\!/G$ obtained as the homotopy quotient by the action. An explicit model for the homotopy quotient is given by the bar resolution:
\begin{align*}
(M/\!/G)_p =C^{\infty}(-,G)^p\times C^{\infty}(-,M), &\quad d_0(g_1,\cdots,g_p,x)=(g_2,\cdots,g_p,x)
\\
&\quad d_i(g_1,\cdots,g_p,x)=(g_1,\cdots, g_ig_{i+1},\cdots, g_p,x)
\\
&\quad d_p(g_1,\cdots,g_p,x)=(g_1,\cdots,g_{p-1},g_px).
\end{align*}
Since this is a simplicial manifold, the de Rham comparison in Corollary \ref{simpmans} applies. We will unravel the de Rham theorem in this setting and consider the general case of $G$, possibly noncompact. We first recall the work of Getzler  \cite{Getzler} on equivariant de Rham cohomology for noncompact Lie groups. Consider the complex $C^*(G,\CC[\mathfrak{g}]\otimes \Omega^*(M))$ whose cochains are smooth maps 
$$f:G^p\times \mathfrak{g}\to \Omega^*(M)$$
and whose differential is given by $d_G=(\bar d+\bar \iota) +(d+\iota)$, where $\bar d$ and $\bar \iota$ are built by pulling back functions along the simplicial maps and using the adjoint action on the Lie algebra (\cite[Section 2.1]{Getzler}). In the case where $G$ is compact and connected, averaging over the group shows that the cohomology in the $\bar d$ direction vanishes in degrees $p>0$ (\cite[Lemma 2.18]{KT}). Passing to the kernel of $\bar d$ in chain degree 0 yields precisely the Cartan model for equivariant forms. 
\begin{definition}[Getzler]
Let $G$ be a Lie group and let $M$ be a $G$-manifold. We define the equivariant de Rham cohomology of $M$ by
$$H^*_{G,{\rm dR}}(M;\CC)=H^*(C^*(G,\CC[\mathfrak{g}]\otimes \Omega^*(M), d_G)$$
\end{definition}

The de Rham cohomology of $M/\!/G$ in our sense turns out to be the same as Getzler's version. In fact, this follows immediately from Getzler's comparison \cite[Theorem 2.2.3]{Getzler}. We have the following.
\begin{theorem}\label{getzthm}
Let $G$ be a Lie group and let $M$ be a $G$-manifold. Then we have isomorphisms 
$$H^*(EG\times_{G}M;\CC)\cong H^*_{\rm dR}(M/\!/G;\CC)\cong H_{G}^*(M;\CC)$$
where on the left we have the usual Borel equivariant cohomology, the center is the de Rham cohomology of the stack $M/\!/G$ (Definition \ref{derham}), and the right is Getzler's equivariant de Rham cohomology.  
\end{theorem}
\begin{proof}
In Theorem \ref{masterthm}, setting $X=Y=M/\!/G$ and $f={\rm id}$ yields the left isomorphism. The right isomorphism follows from \cite[Theorem 2.2.3]{Getzler}, since the bar complex $\Omega(\CC,\Omega^*(G),\Omega^*(M))$ agrees with our definition of $\Omega^*(M/\!/G;\CC)$, when $M/\!/G$ is given by the concrete model described above. 
\end{proof}

Armed with Theorem \ref{getzthm}, we have the following calculation of the differential cohomology of $M/\!/G$.

\begin{proposition} Let $G$ be a Lie group and let $M$ be a $G$-manifold. Then the hexagon diagram in Theorem \ref{cohfiberdiag} is given by 
\begin{equation}\label{equivariant}
\xymatrix@C=.1cm{
 &[M/\!/G,\mathcal{H}(\ast)]\ar[rr]^-{d} \ar[dr]^-{a} &  & \Omega^*_{G,bas, cl}(M)\ar[dr]^-{q} &
\\ 
 H^{*-1}_{G}(M,\CC)\ar[dr]\ar[ru] & &\widehat{H}^*(M/\!/G)\ar[dr]^-{\mathcal{I}}\ar[ru]^-{\mathcal{R}} && H^*_{G}(M;\CC)
\\
&H^{*-1}_{G}(M,\CC^{\times})\ar[rr]^-{\beta}\ar@{^{(}->}[ru]^-{j} &&H_{G}^*(M;\ZZ)\ar[ru]^-{c} & 
}
\end{equation}
where $H_G(M;A)$ denotes the Borel equivariant cohomology of $M$ with coefficeints in $A$, $\Omega^*_{G,bas,cl}(M)$ denotes the basic closed forms on $M$ and the map $q:\Omega^*(M)^G\to  H^*_{G}(M;\CC)$ denotes the map inclusion of basic forms. 
\end{proposition}

\begin{remark}
When $G$ is finite, this reproduce the equivariant differential cohomology hexagon of K\"ubel and Thom \cite[Theorem 3.6]{KT}. For arbitrary $G$, the two definitions differ in the upper right corner. However, we will see that we do recover the right equivariant differential forms in this corner if we work with a different stack. 
\end{remark}

We conclude this subsection by computing the differential cohomology in the case where $M=\ast$, i.e., the differential cohomology of the stack $\mathbf{B}G$. 

\begin{proposition}\label{diffcohbg}
Let $G$ be a compact and connected Lie group. Then we have an isomorphism of graded abelian groups
$$\widehat{H}^n(\mathbf{B}G;\ZZ)\cong \left\{\begin{array}{cc}
H^{n-1}(BG;\CC^{\times}) & n>0
\\
\ZZ & n=0
\end{array}\right.
$$
\end{proposition}
\begin{proof}
Clearly, $\Omega^n_{cl}(\ast)^G=0$ for all $n> 0$. Hence, the map $j$ in \eqref{equivariant} is an isomorphism in degrees $n>0$. For $n=0$, every complex number $z\in \CC$ defines a closed 0-form on $\ast$, which is invariant with respect to the trivial action. Since $H^{-1}(BG;\CC)\cong H^{-1}(BG;\CC^{\times})=0$, inspection of the diagram \eqref{equivariant} shows that the map $\mathcal{I}$ is an isomorphism for $n=0$. 

\end{proof}

We will now describe the ring sturcture. Let $\beta:H^*(X;\CC^{\times})[1]\to H^*(X;\ZZ)$ denote the Bockstein homomorphism, viewed as a map of graded abelian groups (with $[1]$ denoting the shift in degree by 1). Then $H^*(X;\CC^{\times})[1]$ is a graded module over the graded ring $H^*(X;\ZZ)$ induced by the mixed cup product pairing 
\begin{equation}\label{moduleflatZ}
H^*(X;\ZZ)\times H^*(X;\CC^{\times})[1]\to H^*(X;\CC^{\times})[1], \quad (x,y)\mapsto x\cup y.
\end{equation}
turns $H^*(X;\CC^{\times})[1]$ into a graded module over the graded ring $H^*(X;\ZZ)$. In particular, we have a pairing
\begin{equation}\label{bockact}
\mu:H^*(X;\CC^{\times})[1]\otimes H^*(X;\CC^{\times})[1]\to H^*(X;\CC^{\times})[1], \quad \mu(x\otimes y)=\beta(x)\cdot y,
\end{equation}
which preserves the degree with the shifts.

\begin{theorem}\label{bgring}
Let $G$ be a compact and connected Lie group. Then we have an isomorphism of graded-commutative rings
$$\widehat{H}^{\ast}(\mathbf{B}G;\ZZ)\cong {\rm Sym}_{\ZZ}^{\rm gr}(H^*(BG;\CC^{\times})[1])/\langle xy-\mu(x,y)\rangle
$$
where $\mu$ is the action \eqref{bockact} and ${\rm Sym}_{\ZZ}^{\rm gr}(H^*(X;\CC^{\times})[1])$ denotes the graded-symmetric algebra over $\ZZ$. 
\end{theorem}
\begin{proof}
This is a simple unwinding of the Delign\'e Beilinson cup product structure. By the universal property, the flat inclusion 
$$j:H^*(BG;\CC^{\times})[1]\to \widehat{H}^*(\mathbf{B}_{\nabla}G;\ZZ)$$
in \eqref{equivariant2} induces a map of algebras
$$
\bar j:{\rm Sym}_{\ZZ}(H^*(BG;\CC^{\times})[1])\to \widehat{H}^*(\mathbf{B}_{\nabla}G;\ZZ)
$$
This map factors through the ideal generated by $xy-\mu(x,y)$, which follows directly from the formula for the Deligne--Beilinson cup product of flat classes $j(x)\cup_{\rm DB}j(y)=j(\beta(x)\cdot y)$. Consider the canonical inclusion of graded $\ZZ$-modules
$$
\ZZ[0]\oplus H^*(BG;\CC^{\times})[1]\to {\rm Sym}_{\ZZ}(H^*(BG;\CC^{\times})[1])/\langle xy-\mu(x,y)\rangle, \quad (n,z)\mapsto n+z
$$ 
We claim that this map is surjective. Indeed, for every monomial $z_1\cdots z_k$ with $k\geq 2$, the relation 
$$z_1\cdots z_k=\mu(z_1,z_2) z_3\cdots z_{k-2}\Rightarrow z_1\cdots z_k=0,$$
since the two elements have different degrees in the symmetric algebra. The map is surjective onto degree $k\leq 1$ by inspection. Post-composing with the map $\bar j$ yields a commutative diagram 
$$
\xymatrix{
\ZZ[0]\oplus H^*(BG;\CC^{\times})[1]\ar[r]^-{i}\ar@/_1pc/[dr]_{\cong}^{f} & {\rm Sym}_{\ZZ}(H^*(BG;\CC^{\times})[1])/\langle xy-\mu(x,y)\rangle\ar[d]^-{\bar j}
\\
 &\widehat{H}^*(\mathbf{B}_{\nabla}G;\ZZ)
}
$$
with $i$ surjective and the isomorphism $f$ given by Proposition \ref{diffcohbg} as the map $(n,x)\mapsto n+j(x)$. This implies that $\bar j$ is an isomorphism. 
\end{proof}

\subsection{Equivariant differential cohomology and the Weil model}

In the case where $G$ is a compact Lie group, the previous Borel type construction of equivariant differential cohomology may seem to fall short as a good definition. Indeed, the upper right corner of the diagram \eqref{equivariant} only gives basic forms on $M$ instead of the Cartan or Weil model for equivariant forms. 

In \cite{KT}, the differential cohomology of a $G$-manifold was defined via the hypercohomology of a certain triple graded complex. The advantage of this construction is that it does yield a differential form component that agrees with the Cartan model for equivariant differential forms, when $G$ is compact and connected. The disadvantage is that the complex does not resemble the Delign\'e complex. Here we take an alternative perspective: instead of trying to build an ad-hoc definition for the equivariant Delign\'e complex, our definition of differential cohomology does not change. As in the Borel equivariant perspective, we define the equivariant differential cohomology to be just the usual Delign\'e cohomology of a certain homotopy orbit stack. 

Consider the homotopy quotient stack
$$M_{G,\nabla}:=M\times \Omega^1(-;\mathfrak{g})/\!/G$$
where $G$ acts diagonally via $g(x,\alpha)=(g^*\theta+{\rm Ad}_{g^{-1}}\alpha, g^{-1}\cdot x)$, where $\theta$ is the Maurer--Cartan form. The homotopy quotient admits an explicit simplicial model via the bar resolution:
$$(M_{G,\nabla})_p =C^{\infty}(-,G)^p\times C^{\infty}(-,M)\times \Omega^1(-,\mathfrak{g}),$$
where the face maps are given objectwise by
\begin{align*}
 d_0(g_1,\cdots,g_p,x,\alpha) &=(g_2,\cdots,g_p,x,\alpha)
\\
 d_i(g_1,\cdots,g_p,x,\alpha)&=(g_1,\cdots, g_ig_{i+1},\cdots, g_p,x,\alpha)
\\
 d_p(g_1,\cdots,g_p,x,\alpha)&=(g_1,\cdots,g_{p-1},g_p(x,\alpha))
\end{align*}
with the action $g_p(x,\alpha)$ given above. 

The main result of Freed and Hopkins work in \cite{FH} is a computation of the complex of basic differential forms on the stack $M_{G,\nabla}$. They show the following.
\begin{theorem}\cite[Theorem 7.28]{FH}\label{freedhopkinsfrms}
We have an isomorphism of complexes
$$(\Omega^*_{bas}(M_{G,\nabla}),d)\cong ((\Omega^*(M)\otimes W(\mathfrak{g}))_{bas}, d_M+d_W)$$
where $((\Omega^*(M)\otimes W(\mathfrak{g}))_{bas}, d_M+d_W)$ is the Weil model for equivariant differential forms. 
\end{theorem}

Next we apply Theorem \ref{masterthm} to the stack $M_{\nabla}G$. Since $M_{\nabla}G$ is not a simplicial manifold, we will need the general version, when $f\neq {\rm id}$. We have the following. 
\begin{proposition}\label{nabladerham}
We have isomorphisms
$$H^*_{\check{C}}(M_{G,\nabla};\ZZ)\cong H^*_{\sing}(M_{G,\nabla};\ZZ)\cong H^*(EG\times_{G}M;\ZZ)$$
and 
$$H^*_{\check{C}}(M_{G,\nabla};\CC)\cong H^*_{\sing}(M_{G,\nabla};\CC)\cong H^*_{dR}(M/\!/G;\CC)\cong H^*(EG\times_{G}M;\CC)$$
\end{proposition}
\begin{proof}
In Theorem \ref{masterthm}, take $X=M/\!/G$, $Y=M_{\nabla}G$ and let $f:Y\to X$ be the map that projects out $\Omega^1(-;\mathfrak{g})$. Since $X$ is a simplicial manifold, both claims will follow provided that $f$ is a geometric equivalence. Since $\Delta^{\rm op}$ is a sifted category, the functor $\sing$ commutes with both products and homotopy colimits, hence also homotopy quotients by $\infty$-group actions \cite{NSS}. We have 
\begin{align}
\sing M_{G,\nabla} &\simeq \sing \left( M\times \Omega^1(-,\mathfrak{g})/\!/ G\right) \nonumber
\\
&\simeq \sing M\times \sing  \Omega^1(-,\mathfrak{g})/\!/\sing G, \label{bgsimpl}
\end{align}
Thus, to show that $f$ is a geometric weak equivalence, it suffices to show that the projection induces a weak equivalence
$$
\sing M\times \sing  \Omega^1(-,\mathfrak{g})/\!/\sing G\to \sing M /\!/\sing G \simeq \sing(M/\!/G).
$$
The above map is clearly surjective on $\pi_0$, so it suffices to show that the homotopy fibers are contractible. At any point in the base, the homotopy fiber of the projection is weakly equivalent to $\sing  \Omega^1(-,\mathfrak{g})$, so we must verify contractibility of this space. 

By  definition, $\sing\Omega^1(-,\mathfrak{g}) _n=\Omega^1(\Delta^n_{e},\mathfrak{g}),$ with face and degeneracy maps given by pulling back forms along the coface and codegeneracy maps \eqref{coface} and \eqref{codegen}. Applying \cite[Corollary 17]{Grady} to the map $0:\ast\to \Omega^1(-;\mathfrak{g})$ that picks out the zero form on $\RR^0$ (by Yoneda), contractibility will follow provided that the set of relative concordance classes (see \cite{Grady} for notation)
$\Omega^1(-;\mathfrak{g})[\Delta^n_n;\partial\Delta^n_{st}],$ contains only the class of the zero form for all $n\geq 0$ (set $\partial \Delta^n_{st}=\emptyset$ when $n=0$). To prove this, choose a non increasing smooth function $\phi:\RR=\Delta^1_e\to \RR$ vanishing on a neighbohood of 1 and constant equal to 1 on a neighborhood of 0.  Then any form $\mathcal{A}\in \Omega^1(\Delta^n_e,\mathfrak{g})$ is concordant to the zero form by the interpolating form
\begin{equation}\label{interpolatezero}
p_1^*\phi\cdot p_n^*\mathcal{A}\in \Omega^*(\Delta^n_e\times \Delta^1_e),
\end{equation}
where $p_n:\Delta^n_e\times \Delta^1_e\to \Delta^n_e$ and $p_1:\Delta^n_e\times \Delta^1_e\to \Delta^1_e$ are the projections. Clearly if $\mathcal{A}$ vanishes on an open neighborhood of $\partial \Delta^n_{st,e}$, then the concordance \eqref{interpolatezero} is constant equal to $0$ on a neighborhood of $\partial \Delta^n_{st}$. Hence \eqref{interpolatezero} defines a relative concordance. This proves that $\sing \Omega^1(-,\mathfrak{g})$ is weakly contractible, as claimed.
\end{proof}

\begin{proposition}
Let $G$ be a Lie group acting on a smooth manifold $M$. Then the differential cohomology hexagon takes the form 
\begin{equation}\label{equivariant2}
\xymatrix@C=.1cm{
 &[M_{G,\nabla},\mathcal{H}(\ast)]\ar[rr]^-{d} \ar[dr]^-{a} &  & \Omega^*_{G}(M)_{cl}\ar[dr]^-{q} &
\\ 
 H^{*-1}_{G}(M,\CC)\ar[dr]\ar[ru] & &\widehat{H}^*(M_{G,\nabla};\ZZ)\ar[dr]^-{\mathcal{I}}\ar[ru]^-{\mathcal{R}} && H^*_{G}(M;\CC)
\\
&H^{*-1}_{G}(M,\CC^{\times})\ar[rr]^-{\beta}\ar@{^{(}->}[ru]^-{j} &&H_{G}^*(M;\ZZ)\ar[ru]^-{c} & 
}
\end{equation}
where $\Omega^*_{G}(M)_{cl}$ denote the subgroup of $d=d_M+d_W$ closed forms in the Weil model for equivariant forms (Theorem \ref{freedhopkinsfrms}) and $H_G(M;A)$ denote the Borel equivariant cohomology of $M$ with coefficients in $A$.
\end{proposition}
\begin{proof}
This follows immediately from Theorem \ref{freedhopkinsfrms} and Proposition \ref{nabladerham}. 
\end{proof}

We now proceed with the computation when $M=\ast$, which computes the differential cohomology of the classifying stack of principal $G$-bundles with connection $\mathbf{B}_{\nabla}G$. We first identify the underlying graded abelian group, and then identify the ring structure subsequently. 
\begin{proposition}\label{diffcohbgnable}
Let $G$ be compact connected Lie group. Then we have 
$$
\widehat{H}^n(\mathbf{B}_{\nabla}G;\ZZ)\cong \left\{\begin{array}{cc} 
H^n(BG;\ZZ) & n\text{ even}
\\
H^{n-1}(BG;\CC^{\times}) & n\text{ odd}
\end{array}\right. 
$$

\end{proposition}
\begin{proof}
If $n$ is even, then $\Omega^n_{G}(\ast)_{cl}=I^n(\mathfrak{g}^{\vee})$, $H^{n-1}(BG;\CC)=0$, and the map $q$ is an isomorphism. By exactness of the upper sequence in the diagram, $[M_{G,\nabla},\mathcal{H}(\ast)]=0$ and $\mathcal{I}$ is injective. But $\mathcal{I}$ is also surjective. Indeed, this follows immediately from property (6) of Theorem \ref{cohfiberdiag}, since $q$ is an isomorphism and the fiber product in (6) is isomorphic to just $H^n_{G}(M;\ZZ)$ via the projection onto the first factor. 

For $n$ odd, we have $\Omega^n_{G}(\ast)_{cl}=0$ and the map $j$ in \eqref{equivariant2} is an isomorphism. 
\end{proof}

As a corollary of Proposition \ref{diffcohbgnable}, we recover the existence of unique differential refinements of integral characteristic forms and even torsion integral characteristic classes. 
\begin{corollary}
If $n$ is even, then any integral class in $H^n(BG;\ZZ)$ admits a unique differential refinement. 
\end{corollary}

We now compute the ring structure. As in the previous section, consider $H^*(X;\CC^{\times})[1]$ as a module over $H^*(X;\ZZ)$ via the mixed cup product pairing. By restriction, we may consider it as a module over the subalgebra $H^{ev}(X;\ZZ)$ of even degree elements. Moreover, acting on odd degree elements in the shift $H^*(X;\CC^{\times})[1]$ preserves the degree. Hence, we can consider $H^{ev}(X;\CC^{\times})[1]$ as a graded algebra over $H^{ev}(X;\ZZ)$. We have a bilinear pairing
\begin{equation}\label{nupairing}\nu: H^{ev}(X;\CC^{\times})[1]\otimes_{H^{ev}(X;\ZZ)}H^{ev}(X;\CC^{\times})[1]\to H^{ev}(X;\ZZ)
\end{equation} 
given by $\nu(x,y)=\beta(x)\beta(y)$, where $\beta$ is the Bockstein. We have the following.

\begin{theorem}\label{bnablagring}
There is an isomorphism of graded-commutative rings 
$$\widehat{H}^*(\mathbf{B}_{\nabla}G;\ZZ)\cong {\rm Sym}^{\rm gr}_{H^{ev}(BG;\ZZ)}\left(H^{ev}(BG;\CC^{\times})[1]\right)/\langle xy-\nu(x,y)\rangle$$
where $\nu$ is the bilinear pairing \eqref{nupairing}
\end{theorem}
\begin{proof}
Equip $\widehat{H}^*(\mathbf{B}_{\nabla}G;\ZZ)$ with the $H^{ev}(BG;\ZZ)$-module structure obtained from the isomorphism in Proposition \ref{diffcohbgnable} by
$$H^{ev}(BG;\ZZ)\otimes \widehat{H}^*(\mathbf{B}_{\nabla}G;\ZZ)\to \widehat{H}^*(\mathbf{B}_{\nabla}G;\ZZ), \quad (x,y)\mapsto \mathcal{I}^{-1}(x)\cup_{{\rm DB}}y.$$
 The flat map $j$ in \eqref{equivariant2} gives an $H^{ev}(BG;\ZZ)$-module map 
$$
H^{ev}(BG;\CC^{\times})[1]\to \widehat{H}^*(\mathbf{B}_{\nabla}G;\ZZ)
$$  
which induces the corresponding map $\bar j$ on the graded symmetric algebra over $H^{ev}(BG;\ZZ)$. This map descends to the quotient since 
$$j(x)\cup_{\rm DB}j(y)=\mathcal{I}j(\beta(x)y)=\beta(x)\beta(y).$$
The proof that $\bar j$ is an isomorphism now proceeds exactly as in the proof of \eqref{bgring}, replacing the inclusion $i$ in the commutative triangle by the inclusion
$$H^{en}(BG;\ZZ)\oplus H^{ev}(BG;\CC^{\times})[1]\to {\rm Sym}^{\rm gr}_{H^{ev}(BG;\ZZ)}(H^{ev}(BG;\CC^{\times})[1])/\langle xy-\nu(x,y)\rangle,$$
and the curved isomorphism by the map $f(x,y)=\mathcal{I}^{-1}(x)+j(y)$, which is an isomorphism by Proposition \ref{bnablagring}.
\end{proof}

\end{document}